\documentclass[11pt]{amsart}
\usepackage{amssymb}
\usepackage{amscd}
\usepackage{amsmath}
\usepackage{comment}
\usepackage{color}
\usepackage[dvipsnames]{xcolor}
\usepackage{url}
\usepackage{hyperref}

\usepackage{float,graphicx,mathtools}              % Package for adding figures
\usepackage{array}              % Array package
\usepackage{tikz}               % Allows including graphs

\usetikzlibrary{arrows,positioning} % Allows for fancy arrow drawings
\usetikzlibrary{patterns}       % Allows for patterns
\usetikzlibrary{decorations.pathreplacing}
\tikzset
{
  >=stealth',
  punkt/.style=
  {
    circle,
    draw=black, very thick,
    fill=Apricot,
    text width=10mm,
    text centered
  },
  pil/.style=
  {
    ->,
    thick,
    shorten <=2pt,
    shorten >=2pt,
  }
}

\newtheorem{theorem}{Theorem}[section]
\newtheorem{cor}[theorem]{Corollary}
\newtheorem{lemma}[theorem]{Lemma}
\newtheorem{prop}[theorem]{Proposition}

\newtheorem*{theorem*}{Main Theorem}

\newtheorem*{theorem**}{Theorem}

  {\par \hfill \fbox{}}

\theoremstyle{definition}

\theoremstyle{definition}

\newtheorem{defi}[theorem]{Definition}

\newtheorem{rem}[theorem]{Remark}
\newtheorem{remark}[theorem]{Remark}

\newcommand{\EL}{\mathcal{L}}

\newcommand{\C}{\mathbb{C}}
\newcommand{\N}{\mathbb{N}}

\newcommand{\Ker}{\textnormal{Ker}\,}

\newcommand{\R}{\mathbb{R}}

\newcommand{\lamdba}{\lambda}
\newcommand{\y}{\textnormal{\textbf{y}}}

\newcommand{\x}{\textnormal{\textbf{x}}}
\newcommand{\B}{\mathcal{B}}
\newcommand{\HH}{\mathcal{H}}

\newcommand{\Lat}{\text{Lat} \ }
\newcommand{\Red}{\text{Red} \ }

\newcommand{\Impart}{\textnormal{Im}\,}

\newcommand{\ST}{\mathcal{S}_T}
\newcommand{\Ran}{\operatorname{Ran}}

\begin{document}

\title[Invariant subspaces for operators with compact imaginary part]{Invariant subspaces for operators with\\ compact imaginary part}
	%   Information for first author
	\author{Norberto Clemente}

%   Information for scond author	
\author{Eva A. Gallardo-Gutiérrez}
	\address{Norberto Clemente  and Eva A. Gallardo-Gutiérrez  \newline
		Departamento de Análisis Matemático y Matemática Aplicada,\newline
		Facultad de CC. Matemáticas,
		\newline Universidad Complutense de
		Madrid, \newline
		Plaza de Ciencias N$^{\underbar{\Tiny o}}$ 3, 28040 Madrid,  Spain
		\newline
		and Instituto de Ciencias Matemáticas ICMAT (CSIC-UAM-UC3M-UCM),
		\newline Madrid,  Spain }
\email{norberto.clemente@icmat.es}
	
\email{eva.gallardo@mat.ucm.es}

	\thanks{Both authors are partially supported by Plan Nacional  I+D grants no. PID2022-137294NB-I00 \& PID2025-169474NB-C21, Spain,
		the Spanish Ministry of Science and Innovation, through the ``Severo Ochoa Programme for Centres of Excellence in R\&D'' 
CEX2023-001347. %and from the Spanish
%National Research Council, through the ``Ayuda extraordinaria a Centros de Excelencia Severo Ochoa'' (20205CEX001). 
\newline
First author also acknowledges support of the  Grant PRE2022-101849 funded by: MICIU/AEI/ 10.13039/501100011033 and the FSE+}



\date{July, 2026}

\begin{abstract}
In this work we study the existence of non-trivial closed invariant subspaces for bounded linear operators with positive compact imaginary part in complex, infinite-dimensional separable Hilbert spaces encompassing, as particular instances, previous results of Foia\c{s}, Hamid, Onica, and Pearcy \cite{hamidonica}. Our approach builds on the Aronszajn–Smith invariant subspace procedure for quasitriangular operators while exploiting properties of hyponormal operators that naturally arise in the proof. Given a bounded linear operator \(T\), we consider the class
\[
\mathcal{S}_T=\{Q\in\EL(\HH):(I-Q)TQ\text{ is self-adjoint}\},
\]
introduced in this framework by the authors in \cite{clemgallard} and prove that \(T\) admits a non-trivial closed invariant subspace whenever there exists a positive contraction \(Q\in\mathcal{S}_T\) such that either the spectrum of \(Q\) has zero density or \(Q\) is a trace-class perturbation of a diagonal operator, analyzing, further, those $Q$'s with disconnected spectrum. As an application, we address a question posed by Foia\c{s}, Hamid, Onica and Pearcy \cite{hamidonica} when the real part of \(T\) is diagonalizable, showing that, the existence of non-trivial closed invariant subspaces is characterized by the existence of a positive contraction satis\-fying a simple operator inequality, which, by means of Douglas theorem, singles out a factorization relation.
\end{abstract}

\maketitle

\section{Introduction}

Understanding the structure of bounded linear operators on Hilbert spaces often relies on decompositions induced by projections and invariant subspaces. Nevertheless, even for the simple class of compact perturbations of self-adjoint operators, the long-standing question regarding the existence of non-trivial closed invariant subspaces in complex, separable, infinite dimensional Hilbert spaces for such operators remains nowadays open (we refer to the classical works by Livsic \cite{livsic}, Macaev \cite{macaev} and Gohberg-Krein \cite{krein}). Moreover, even for compact perturbations of normal operators $N+K$ when $K$ is finite rank the question is unsettled and we refer to the recent works \cite{GG,GG3,GG4} and the references therein.

\smallskip

Since every bounded linear operator $T$ on a Hilbert space $\HH$ can be written in the form $$T=H+iK$$ where both $H$ and $K$ are the self-adjoint operators
$H=(T+T^{*})/2$ and $K=(T-T^{*})/2i$,
(usually called the real and imaginary parts of $T$, respectively) it is straightforward that an operator $T$ is a compact perturbation of a self-adjoint operator if and only if its imaginary part is compact.

\smallskip

Compact perturbations of self-adjoint (or normal) operators are examples of the so-called \textit{quasitriangular} operators, a class introduced by Halmos~\cite{Halmos} in the sixties  motivated by the classical theorem of Aronszajn and Smith \cite{Aron1}. Recall that a linear bounded operator $T$ on $\HH$ is said to be quasitriangular if there exists a sequence $\{P_n\}_{n\in\N}$ of finite-rank orthogonal projections converging to the identity $I$ in the strong operator topology such that
$$\|(I-P_n)TP_n\|\rightarrow 0 \quad n\to\infty.$$
A remarkable theorem of Apostol, Foiaş and Voiculescu \cite{apostolfoiasvoicu} and Douglas and Pearcy \cite{douglaspearcynonq} ensures that every non-quasitriangular operator $T$ has a non-trivial closed invariant subspace. Indeed, moreover, it has a non-trivial closed hyperinvariant subspace, that is, a subspace that is invariant under every operator that commutes with  $T$. Accordingly, the  \emph{Invariant Subspace Problem} is reduced to studying the class of quasitriangular operators from the standpoint of invariant subspaces.

\smallskip

A closer look at the Aronszajn and Smith Theorem yields at large that for any quasitriangular operator and any sequence of finite-rank orthogonal projections $\{P_n\}_{n\in \mathbb{N}}$ converging to the identity in the strong operator topology and such that $\|(I-P_n)TP_n\|\rightarrow 0$ as $n\to \infty$, there exist a subsequence $\{P_{n_k}\}_{k\in \mathbb{N}}$ of $\{P_n\}_{n\in \mathbb{N}}$ and a sequence of finite-rank projections $\{Q_{n_k}\}_{k\in \mathbb{N}}$ satisfying
\begin{itemize}
\item $Q_{n_k}\leq P_{n_k}$ for every $k\in\mathbb{N}$,
\item $Q_{n_k}$ converges  to a self-adjoint operator $Q$ in the weak operator topology,
\item $0\lneq Q \lneq I$,
\item $\|(I-Q_{n_k})TQ_{n_k}\|\longrightarrow 0$ as $k\to\infty$.
\end{itemize}
%provides a  \emph{Aronszajn-Smith invariant subspace procedure} states

\smallskip

Deckard, Douglas and Pearcy showed in \cite{douglaspearcydeckard} that this positive contraction $Q$ verifies $\Ker (I-Q)$ is invariant under $T$ and $\Ker Q$ is invariant under $T^{*}$.  Note that none of these subspaces can be the whole of $\HH$ since $Q$ is neither $0$ nor $I$. In particular, if $Q$ is not a \emph{quasiaffinity}, that is, either $\Ker Q\neq 0$ or $\Ker (I-Q)\neq 0$ (or equivalently, if the point spectrum of $Q$ intersects $\{0,1\}$), the operator $T$ has non-trivial closed invariant subspaces. Accordingly,  studying those  $Q$'s arising in the \emph{Aronszajn-Smith invariant subspace procedure} provides significant information regarding the existence of invariant subspaces for the given operator $T$.

%Then, one possible approach for solving the invariant subspace problem would be proving that one of these subspaces is not zero. Indeed,
%However, since for separable complex infinite-dimensional Hilbert spaces the set of finite-rank orthogonal projections is dense in the set of positive contractions with respect to the weak operator topology, in principle we have no further restrictions for this operator $Q$ but the convergence included above. %More details on this procedure can be found in  \cite[Lemma 5.2]{radjavi}.

\smallskip

Motivated by such an approach, our main aim is to pursue a strategy inspired by the work of Foiaş, Hamid, Onica, and Pearcy \cite{hamidonica}, itself rooted in the earlier work of Foia\c{s}, Pasnicu, and Voiculescu \cite{Pasnicu}, where the imaginary part of $T$ is assumed to be compact and positive. In such a case, whenever the positive contraction $Q$ obtained via the Aronszajn--Smith procedure has an eigenvalue $\lambda\in (0,1)$, it follows that $T$ admits a non-trivial closed hyperinvariant subspace provided it is not a multiple of the identity. Indeed, this is achieved by establishing the existence of a non-trivial closed reducing subspace for $T$ contained in $\Ker K$. Recall that a subspace $M$ is reducing for $T$  if it is invariant under both $T$ and its adjoint $T^*$, and in such a case, $T$ is said to be \emph{reducible}.

\smallskip

In this framework, we point out that the authors studied in \cite{clemgallard} the self-adjoint operators arising from the Aronszajn--Smith invariant subspace procedure for operators with compact imaginary part answering, in particular, a question posed by Foia\c{s}, Hamid, Onica, and Pearcy concerning the necessity of the assumption $K\geq 0$. As a  particular instance, they exhibited a class of irreducible bounded operators with nonzero compact imaginary part with a rich lattice of invariant subspaces. Accordingly, the positivity assumption plays a crucial role and their approach cannot be extended directly to a broader setting. Likewise,  they introduce the subclass $\mathcal{S}_T\subset \mathcal{B}(\mathcal{H})$ of the linear bounded operators acting on $\mathcal{H}$
$$
\mathcal{S}_T=\{Q\in\mathcal{B}(\mathcal{H}):\, (I-Q)TQ \text{ is self-adjoint} \},
$$
and show that every non-scalar quasitriangular operator with $K\geq 0$ (not necessarily compact) such that there exists a self-adjoint $Q\in \mathcal{S}_T$ with eigenvalues in  $(0,1)$ always has non-trivial closed \emph{hyperinvariant subspaces}, which extends Foia\c{s}, Hamid, Onica and Pearcy's Theorem to a larger class of operators.

\smallskip

Moreover, by studying the class $\mathcal{S}_T$, the authors provided a new proof of a theorem of Lomonosov \cite{Lomonosov2} on the existence of non-trivial \emph{real invariant subspaces} for compact perturbations of self-adjoint operators and proved, in the general scenario, that every linear bounded operator acting on a separable, infinite dimensional, complex Hilbert space $\mathcal{H}$ has a non-trivial closed invariant subspace if and only if for each linear bounded operator $T$ there exists a self-adjoint operator $Q\in \mathcal{S}_T$, other than the zero and the identity operators.

\smallskip

In this work, our goal will be studying the existence of non-trivial closed invariant subspaces of operators with compact (positive) imaginary part under alternative spectral assumptions on the operator $Q$ arising from the Aronszajn--Smith procedure. As a key tool in our analysis hyponormal operators will play a role, and as an application, we will address a question posed by Foia\c{s}, Hamid, Onica and Pearcy \cite{hamidonica} when the real part of \(T\) is diagonalizable.

\smallskip

The rest of the paper is organized as follows. In Section~2, we work within the framework of the Aronszajn--Smith procedure, building on the main result of Foia\c{s}, Pasnicu, and Voiculescu \cite{Pasnicu} while Section~3 is devoted to the more general setting of the class $\mathcal{S}_T$, where $T$ has positive imaginary part.
In particular, the following theorem summarizes the main results of Sections~2 and~3 encompassing \cite[Theorem 1.6]{hamidonica}, Theorem~\ref{propiedadesQSTthmPasnicu}, Proposition~\ref{thmqy(1-q)invertibles}, Corollary~\ref{Kqtraceclass}, and Theorem~\ref{propiedadesQSTthm}:

\begin{theorem*}\label{mainthm}
Let $\HH$ be a complex, separable, infinite dimensional Hilbert space and $T=H+iK$ a linear bounded operator on $\HH$ with imaginary part $K\geq 0$ and compact. Let $Q\in\ST$ be a positive contraction obtained through the Aronszajn-Smith procedure. Then $T$ has non-trivial closed invariant subspaces whenever one of the following conditions holds:
\begin{enumerate}
\item The point spectrum of $Q$ is non-void, $\sigma_p(Q)\neq \emptyset$.
\item The essential spectrum of $Q$ has unidimensional Lebesgue measure zero, $m_1(\sigma_e(Q))=0$. More generally, whenever there exists a nonempty open interval $I$ on which the essential spectrum $\sigma_e(Q)$ has zero Lebesgue measure, that is,
\[
\sigma_e(Q)\cap I\neq\emptyset
\quad\text{and}\quad
m_1(\sigma_e(Q)\cap I)=0.
\]
\item The operator $Q(I-Q)$ is invertible, or
\item the operator $Q$ admits a decomposition $Q=D_Q+K_Q$ with $D_Q$ diagonal and $K_Q$ trace-class.
    \end{enumerate}
\end{theorem*}

Observe that item (2) can also be read as follows: If $T$ lacks non-trivial closed invariant subspaces, then the essential spectrum of $Q$ has positive Lebesgue measure in every nonempty open interval that intersects it. 

\smallskip 

The core of our approach is the construction of a naturally associated hyponormal operator for every non-trivial self-adjoint $Q\in\ST$, which leads 
to a characterization of the existence of non-trivial closed invariant subspaces for $T$ (see Theorem \ref{invariant subspaces}). 

\smallskip

In Section~4 we discuss the case where positive contractions $Q\in\mathcal{S}_T$ have a disconnected spectrum. In particular, we prove an analog of Theorem~\ref{propiedadesQSTthmPasnicu} in which the measure-theoretic hypotheses are replaced by the topological condition that $\sigma(Q)$ is disconnected.

\smallskip

Finally, in Section~5 we address the question of Foia\c{s}, Hamid, Onica, and Pearcy \cite{hamidonica} when the real part of $T$ is a diagonalizable operator and the imaginary part of $T$ is $K\geq 0$,  showing that $T$ has non-trivial closed invariant subspaces if and only if there exists a positive contraction $Q\in\mathcal{S}_T$ such that $QK^{1/2}$ factors through $Q^2K^{1/2}$ by means of a contraction.

\section{The Aronszajn--Smith procedure revisited}

The following characterization, obtained by Foiaş, Pasnicu, and Voiculescu \cite{Pasnicu} in the context of the Aronszajn--Smith procedure for quasitriangular operators establishes an equivalence between the existence of asymptotically invariant projections converging weakly to a positive contraction and the existence of suitable completely contractive homomorphisms associated with that contraction.

        \begin{theorem}[Foiaş, Pasnicu, Voiculescu, 1979]\label{Pasnicuthm}
    Let $\mathcal{A}$ be a unital, norm-separable, norm-closed subalgebra of $\EL(\HH)$ and let $Q\in\EL(\HH)$ be a positive contraction different from $0$ and $I$. Then the following statements are equivalent:
    \begin{enumerate}
       \item There exists a sequence $\{Q_n\}_{n\in\N}$ of projections in $\EL(\HH)$ converging to $Q$ in the weak operator topology such that
\[
\|(I-Q_n)AQ_n\|\longrightarrow 0,\qquad A\in\mathcal{A}.
\]

\item Let
\[
M:=\overline{Q\HH}\neq 0,\qquad
N:=\overline{Q(I-Q)\HH}\neq 0,
\]
and let $\pi:\EL(\HH)\to C(\HH)$ denote the quotient map onto the Calkin algebra. Then there exist completely contractive algebra homomorphisms
\[
\tilde{\varphi}:\mathcal{A}\to\EL(M),\qquad
\tilde{\theta}:\pi(\mathcal{A})\to\EL(N),
\]
such that
\[
\tilde{\varphi}(I_\HH)=I_M,\qquad
\tilde{\theta}(\pi(I_\HH))=I_N,
\]
which are uniquely determined by the identities
\[
Q^{1/2}\tilde{\varphi}(A)=\left.AQ^{1/2}\right|_M,\qquad A\in\mathcal{A},
\]
and
\[
(I-Q)^{1/2}\tilde{\varphi}(A)
=\left.\tilde{\theta}(\pi(A))(I-Q)^{1/2}\right|_M,
\qquad A\in\mathcal{A}.
\]
\end{enumerate}
\end{theorem}

In view of the results of \cite{douglaspearcydeckard}, the study of invariant subspaces for $T$ may be reduced to the case in which the positive contraction $Q$ arising from the Aronszajn--Smith procedure satisfies $\Ker Q=\Ker(I-Q)=\{0\}$, or equivalently, $\Ker(Q(I-Q))=\{0\}$. In this setting, the previous theorem assumes the following simpler form.

\begin{cor}\label{corPasnicu}
Let $T\in\EL(\HH)$, and let $\mathcal{A}$ denote the subalgebra of $\EL(\HH)$ generated by $T$ and $I$. Let $Q\in\ST$ be a positive contraction, distinct from $0$ and $I$, arising from the Aronszajn--Smith procedure, and let $\tilde{\varphi}$ and $\tilde{\theta}$ be the homomorphisms given by Theorem~\ref{Pasnicuthm}. If $Q(I-Q)$ is injective, then
$$
Q^{1/2}\tilde{\varphi}(A)=AQ^{1/2},
$$
and
$$
(I-Q)^{1/2}\tilde{\varphi}(A)=\tilde{\theta}(\pi(A))(I-Q)^{1/2}, \qquad A\in\mathcal{A}.
$$
\end{cor}

\smallskip

As mentioned in the introduction,  Foiaş, Hamid, Onica, and Pearcy studied in \cite{hamidonica} the invariant subspaces for operators $T=H+iK$ with positive compact imaginary part $K$, proving, in particular, that if the positive contraction $Q$ arising from the Aronszajn--Smith procedure has an eigenvalue $\lambda\in(0,1)$, then $T$ admits a non-trivial closed reducing subspace contained in $\Ker K$. In particular, if $T$ is not a multiple of the identity, it follows that $T$ has a non-trivial closed hyperinvariant subspace.

\smallskip

Using the framework provided by Theorem~\ref{Pasnicuthm}, we shall show that the positive contraction $Q$ arising from the Aronszajn--Smith procedure must always have either $0$ or $1$ as an eigenvalue whenever there exists a nonempty open interval $I$ on which the essential spectrum $\sigma_e(Q)$ has zero one-dimensional Lebesgue measure. This will also yield the first part of the Main Theorem. To establish these results, we first prove a sequence of auxiliary lemmas.

\smallskip

The first lemma is an immediate consequence of the identities established in Corollary~\ref{corPasnicu}.

\begin{lemma}\label{lemmainyectivestarhomo}
    Let $Q\in\mathcal{S}_T$ be a positive contraction arising from the Aronszajn--Smith procedure for an operator $T\in\EL(\HH)$ with compact imaginary part. Assume that $Q(I-Q)$ is injective. Then the $*$-homomorphism $\tilde{\theta}$ is injective, and
    $$
    \sigma(\tilde{\theta}(\pi(T)))=\sigma_e(T).
    $$
\end{lemma}

The following lemma provides an alternative viewpoint on the Aronszajn--Smith construction by associating to $Q$ a naturally defined hyponormal operator. Recall that an operator $T=H+i K\in\EL(\HH)$ is said to be \emph{hyponormal} if its self-commutator
$$
[T^{*},T]=2i[H,K]
$$
is positive. We remark that it remains unsolved  whether every hyponormal operator admits non-trivial closed invariant subspaces. Brown \cite{scottbrown2} proved that every hyponormal operator with \emph{thick spectrum} has non-trivial closed invariant subspaces, and  a theorem of Berger and Shaw \cite{bergershaw} shows that the invariant subspace problem for hyponormal operators can be reduced to the study of compact perturbations of normal operators (see ~\cite[Corollary~8.5]{Pearcy} and \cite{clemgallard2} for the discussion and recent results).

\smallskip

\begin{lemma}\label{lemmahypog}
Let $T=H+iK\in\EL(\HH)$, where $H$ and $K$ are self-adjoint and $K\geq0$ is compact. Assume  $Q\in\mathcal{S}_T$ is a positive contraction arising from the Aronszajn--Smith procedure and $Q(I-Q)$ is injective. Then the operator
$$
G_Q:=Q-i\tilde{\theta}(\pi(T))
$$
is hyponormal.
\end{lemma}

\begin{proof}
    Since $K$ is compact, it follows that $
    \pi(T)=\pi(H+iK)=\pi(H),$
    and therefore $\pi(T)$ is self-adjoint in the Calkin algebra. In addition, $\tilde{\theta}$ is a $*$-homomorphism, so
    $$
    \tilde{\theta}(\pi(T))^{*}=\tilde{\theta}(\pi(T)).
    $$
    Set
    $$
    A:=\tilde{\theta}(\pi(T)).
    $$
    Then $A=A^{*}$, and so
    $$
    G_Q^{*}=Q+iA.
    $$

    By \cite[Lemma 1.4]{hamidonica}, we have
    $$
    QA-AQ
    =
    2iQ^{1/2}(I-Q)^{1/2}KQ^{1/2}(I-Q)^{1/2}.
    $$
    Therefore,
    $$
    \begin{aligned}
    [G_Q^{*},G_Q]
    &=(Q+iA)(Q-iA)-(Q-iA)(Q+iA)\\
    &=2i(AQ-QA)\\
    &=-2i(QA-AQ)\\
    &=4Q^{1/2}(I-Q)^{1/2}KQ^{1/2}(I-Q)^{1/2}.
    \end{aligned}
    $$
    Since $K\geq 0$, the last operator is positive. Thus
    $$
    [G_Q^{*},G_Q]\geq 0,
    $$
    and hence $G_Q$ is hyponormal.
\end{proof}

Recall that a hyponormal operator $W$ is said to be \emph{pure} if it admits no non-trivial closed reducing subspace on which its restriction is normal. The following theorem shows that the structure of the reducing subspaces of the hyponormal operator $G_Q$ reflects that of $T$. In particular, if $G_Q$ is not pure, then $T=H+iK$ admits a non-trivial closed reducing subspace contained in $\Ker K$ as in \cite[Theorem 1.6]{hamidonica}.

\begin{theorem}\label{lemmaGnopuro}
Let $T=H+iK\in\EL(\HH)$, where $H$ and $K$ are self-adjoint and $K\geq0$ is compact. Assume $Q\in\mathcal{S}_T$ is a positive contraction arising from the Aronszajn--Smith procedure and $Q(I-Q)$ is injective. Then every reducing subspace of the hyponormal operator
    $$
    G_Q:=Q-i\tilde{\theta}(\pi(T))
    $$
    is also a reducing subspace of $T$. Consequently, if $G_Q$ is not pure, then $T$ admits a non-trivial closed reducing subspace contained in $\Ker K$. In particular, if $T$ is not a multiple of the identity, then $T$ has a non-trivial closed hyperinvariant subspace.
\end{theorem}

\begin{proof}
    Let $M$ be a reducing subspace for the operator
    $$
    G_Q=Q-i\tilde{\theta}(\pi(T)).
    $$
    Since both $Q$ and $\tilde{\theta}(\pi(T))$ are self-adjoint, it follows that $M$ reduces each of these operators. In particular, $M$ is invariant under $Q$, and therefore also under every continuous function of $Q$, including $(I-Q)^{1/2}$.

    By Corollary~\ref{corPasnicu},
    $$
    Q^{1/2}\tilde{\varphi}(T)=TQ^{1/2},
    $$
    and
    $$
    (I-Q)^{1/2}\tilde{\varphi}(T)
    =
    \tilde{\theta}(\pi(T))(I-Q)^{1/2}.
    $$
    Since $M$ is invariant under both $(I-Q)^{1/2}$ and $\tilde{\theta}(\pi(T))$, it follows that
    $$
    (I-Q)^{1/2}\tilde{\varphi}(T)M\subseteq M.
    $$
    As $Q(I-Q)$ is injective, the operator $(I-Q)^{1/2}$ is injective, and hence
    $$
    \tilde{\varphi}(T)M\subseteq M.
    $$
    Applying the first identity and using the injectivity of $Q^{1/2}$, we conclude that
    $$
    TM\subseteq M.
    $$

    To prove the invariance under $T^{*}$, observe that
    $$
    \tilde{\varphi}(T)^{*}(I-Q)^{1/2}
    =
    (I-Q)^{1/2}\tilde{\theta}(\pi(T))
    $$
    and
    $$
    \tilde{\varphi}(T)^{*}Q^{1/2}
    =
    Q^{1/2}T^{*}.
    $$
    Arguing exactly as above, we obtain
    $$
    \tilde{\varphi}(T)^{*}M\subseteq M,
    $$
    and therefore
    $$
    T^{*}M\subseteq M.
    $$
    Thus $M$ is a reducing subspace for $T$.

    Now suppose that $G_Q$ is not pure. Then there exists a non-zero closed reducing subspace $M$ of $G_Q$ on which $G_Q|_M$ is normal. Since $G_Q$ is hyponormal, this is equivalent to
    $$
    M\subseteq\Ker[G_Q^{*},G_Q].
    $$
    By the proof of Lemma~\ref{lemmahypog},
    $$
    [G_Q^{*},G_Q]
    =
    4Q^{1/2}(I-Q)^{1/2}KQ^{1/2}(I-Q)^{1/2},
    $$
    and therefore
    $$
    M\subseteq
    \Ker\!\left(KQ^{1/2}(I-Q)^{1/2}\right).
    $$
    Since $M$ is invariant under $Q$, it is also invariant under $Q^{1/2}(I-Q)^{1/2}$. As $Q(I-Q)$ is injective, the operator $Q^{1/2}(I-Q)^{1/2}$ is injective, and consequently
    $$
    M\subseteq\Ker K.
    $$
    The first part of the proof shows that $M$ is a reducing subspace for $T$. In the case $M=\HH$, then $T$ is self-adjoint (so it has non-trivial hyperinvariant subspaces if it is not a multiple of the identity) and if $M$ is non-trivial, then $T$ admits a non-trivial closed reducing subspace contained in $\Ker K$. The final assertion follows from \cite[Theorem~1.4]{hyperinvariantdouglaspearcy}.
\end{proof}

The next result collects the properties of hyponormal operators that will be used throughout the remainder of the paper. The three assertions are consequences of the results established by Putnam in \cite{putnam}; more precisely, (1) is \cite[Theorem~1]{putnam}, (2) is \cite[Lemma~2]{putnam}, and (3) follows from \cite[Lemma~2 and Theorem~4]{putnam}.

\begin{theorem}\label{thmputnam}
    Let $S\in\EL(\HH)$ be a hyponormal operator. Then the following statements hold.
    \begin{enumerate}
        \item
        $$
        \|[S^{*},S]\|\leq \frac{1}{\pi}m_2(\sigma(S)),
        $$
        where $m_2$ denotes the planar Lebesgue measure.

        \item If $S=A+iB$, where $A,B\in\EL(\HH)$ are self-adjoint, then
        $$
        \sigma(A)=\operatorname{proj}_x(\sigma(S)),
        $$
        $$
        \sigma(B)=\operatorname{proj}_y(\sigma(S)),
        $$
        where $\operatorname{proj}_x$ and $\operatorname{proj}_y$ denote the coordinate projections onto the $x$- and $y$-axes, respectively.

        \item If there exists an open interval $I$ such that
        $$
        I\cap\sigma(B)\neq\emptyset
        \quad\text{and}\quad
        m_1(\sigma(B)\cap I)=0,
        $$
        then $S$ is not pure.
    \end{enumerate}
\end{theorem}

In the next theorem, some consequences of the Foiaş--Pasnicu--Voiculescu framework are strengthened for the positive contraction arising from the Aronszajn--Smith procedure regarding operators with compact imaginary part.

\begin{theorem}\label{propiedadesQSTthmPasnicu}
Let $T=H+iK\in\EL(\HH)$, where $H$ and $K$ are self-adjoint and $K\geq 0$ is compact. Assume $Q\in\mathcal{S}_T$ is a positive contraction arising from the Aronszajn--Smith procedure and $Q(I-Q)$ is injective. Then the following statements hold.
    \begin{enumerate}
        \item If $m_1(\sigma(Q))=0$, then $K=0$.

        \item If $m_1(\sigma_e(T))=0$, then $K=0$.

        \item If there exists an open interval $I$ such that
        $$
        \sigma_e(Q)\cap I\neq\emptyset
        \quad\text{and}\quad
        m_1(\sigma_e(Q)\cap I)=0,
        $$
        then $T$ has a non-trivial closed reducing subspace contained in $\Ker K$.

        \item If there exists an open interval $I$ such that
        $$
        \sigma_e(T)\cap I\neq\emptyset
        \quad\text{and}\quad
        m_1(\sigma_e(T)\cap I)=0,
        $$
        then $T$ has a non-trivial closed reducing subspace contained in $\Ker K$.
    \end{enumerate}
In all cases, if $T$ is not a multiple of the identity, then $T$ admits a non-trivial closed hyperinvariant subspace.
\end{theorem}

\begin{proof}
    We apply the results collected in Theorem~\ref{thmputnam} to the hyponormal operator
    $$
    G_Q=Q-i\tilde{\theta}(\pi(T))
    $$
    introduced in Lemma~\ref{lemmahypog}.

    Suppose first that either {\rm(1)} or {\rm(2)} holds. By (2) in Theorem~\ref{thmputnam},
    $$
    \sigma(Q)=\operatorname{proj}_x(\sigma(G_Q))
    \quad\text{and}\quad
    \sigma(\tilde{\theta}(\pi(T)))
    =
    -\operatorname{proj}_y(\sigma(G_Q)).
    $$
    Moreover, Lemma~\ref{lemmainyectivestarhomo} shows that
    $$
    \sigma(\tilde{\theta}(\pi(T)))=\sigma_e(T).
    $$
    Hence, under either assumption {\rm(1)} or {\rm(2)}, the spectrum of $G_Q$ has zero planar Lebesgue measure,
    $$
    m_2(\sigma(G_Q))=0.
    $$
    By statement (1) in Theorem~\ref{thmputnam},
    $$
    [G_Q^{*},G_Q]=0,
    $$
    so $G_Q$ is normal, and Lemma~\ref{lemmahypog} yields
    $$
    K=0.
    $$

    % \textcolor{red}{¿Since
    % $$
    % \sigma_e(Q)\subseteq\sigma(Q),
    % $$
    % statement (3) in Theorem~\ref{thmputnam} implies that $G_Q$ is not pure. The conclusion therefore follows from Lemma~\ref{lemmaGnopuro}.?}

    Next, assume {\rm(3)}. If $\sigma(Q)=\sigma_e(Q)$, then (2) in Theorem~\ref{thmputnam} shows that $G_Q$ is not pure, and the result again follows from Theorem~\ref{lemmaGnopuro}.

    \smallskip

    It remains to consider the case $\sigma(Q)\neq\sigma_e(Q)$. Since $Q(I-Q)$ is injective, neither $0$ nor $1$ is an eigenvalue of $Q$. Thus, $\sigma(Q)\setminus\sigma_e(Q)$ consists of eigenvalues lying in $(0,1)$. In particular, $Q$ has an eigenvalue $\lambda\in(0,1)$, and the conclusion follows directly from \cite[Theorem 1.6]{hamidonica}.

    \smallskip

    Finally, part {\rm(4)} follows directly from statement (3) in Theorem~\ref{thmputnam} and the hyperinvariant subspaces in {\rm(3)} and {\rm(4)} follow by \cite[Theorem~1.4]{hyperinvariantdouglaspearcy}.
    
    % If $\sigma(Q)=\sigma_e(Q)$, then (2) in Theorem~\ref{thmputnam} shows that $G_Q$ is not pure, and the result again follows from Lemma~\ref{lemmaGnopuro}.

    % It remains to consider the case $\sigma(Q)\neq\sigma_e(Q)$. Since $Q(I-Q)$ is injective, neither $0$ nor $1$ is an eigenvalue of $Q$. Thus, $\sigma(Q)\setminus\sigma_e(Q)$ consists of eigenvalues lying in $(0,1)$. In particular, $Q$ has an eigenvalue $\lambda\in(0,1)$, and the conclusion follows directly from \cite[Theorem 1.6]{hamidonica}.
\end{proof}

\begin{remark} Note that the existence of invariant subspaces for $T$ under the assumption of statement (4) in Theorem~\ref{propiedadesQSTthmPasnicu} can, in fact, be obtained without appealing to the Aronszajn--Smith procedure. Indeed, we may assume that $\sigma(T)=\sigma_e(T)$ is connected, since otherwise the existence of a non-trivial invariant subspace follows from the Riesz decomposition theorem. As the imaginary part of $T$ is compact, it follows that $\sigma(T)$ is contained in the real line. Consequently, $\sigma(T)$ is either a singleton or a closed interval.

If $\sigma(T)$ consists of a single point, then $T$ is polynomially compact. Hence, if $T$ is not a multiple of the identity, it admits a non-trivial hyperinvariant subspace. On the other hand, if $\sigma(T)$ is a closed interval, then every non-empty open interval intersecting $\sigma_e(T)=\sigma(T)$ has positive one-dimensional Lebesgue measure. Therefore, there is no open interval $I$ satisfying
$$
\sigma_e(T)\cap I\neq\emptyset
\quad\text{and}\quad
m_1(\sigma_e(T)\cap I)=0.
$$
Thus, condition {\rm(4)} never occurs in this case. However, the conclusion of statement (4) in Theorem~\ref{propiedadesQSTthmPasnicu} gives something more: the existence of a reducing subspace $M$ where the imaginary part of $T$ vanishes.
\end{remark}

Although the last two assertions of Theorem~\ref{propiedadesQSTthmPasnicu} yield the existence of non-trivial reducing subspaces under suitable spectral assumptions on $T$, their significance goes beyond this application. Indeed, they also provide information about the structure of the positive contraction $Q$ arising from the Aronszajn--Smith procedure. More precisely, they identify a broad class of operators for which $Q$ must have either $0$ or $1$ as an eigenvalue. We record this consequence separately.

\begin{cor}\label{corpropiedadesQSTthmPasnicu}
Let $T=H+iK\in\EL(\HH)$, where $H$ and $K$ are self-adjoint and $K\geq0$ is compact. Assume that $T$ admits no non-trivial reducing subspace contained in $\Ker K$, and that there exists an open interval $I$ such that
    $$
    \sigma_e(T)\cap I\neq\emptyset,
    \qquad
    m_1(\sigma_e(T)\cap I)=0.
    $$
    Then every positive contraction $Q\in\mathcal{S}_T$ arising from the Aronszajn--Smith procedure has either $0$ or $1$ as an eigenvalue.
\end{cor}

\section{The class $\ST$ and operators with positive imaginary part}

Given an operator $T\in\EL(\HH)$, we recall that the class of operators introduced in \cite{clemgallard}
$$
\mathcal{S}_T=\{Q\in\EL(\HH):(I-Q)TQ\text{ is self-adjoint}\},
$$
arises naturally in the study of quasitriangular operators through the Aronszajn--Smith procedure. Indeed, if the imaginary part of $T$ is compact and $\{Q_n\}$ is a sequence of projections satisfying
$$
\|(I-Q_n)TQ_n\|\longrightarrow 0,
$$
then every weak operator limit $Q$ of $\{Q_n\}$ belongs to $\mathcal{S}_T$.

\smallskip

Note that when there exists a self-adjoint $Q\in\ST$ it follows, analogously as in the case of positive contractions arising in the Aronszajn-Smith procedure, that $\Ker(I-Q)$ is invariant under $T$ and $\Ker Q$ is invariant under $T^{*}$.

\smallskip

The aim of this section is to investigate the class $\mathcal{S}_T$ when
$$
T=H+iK,
$$
where $H$ and $K$ are self-adjoint and $K\geq0$ is compact, and to relate spectral properties of operators in $\mathcal{S}_T$ to the invariant subspace structure of $T$. We will show that suitable spectral assumptions on an operator $Q\in\mathcal{S}_T$ force the existence of non-trivial closed reducing subspaces for $T$. In several situations, these results also yield non-trivial closed hyperinvariant subspaces whenever $T$ is not a scalar multiple of the identity.

\smallskip

Unless otherwise stated, we assume that $Q$ is a positive contraction, as is the case for the operators arising from the Aronszajn--Smith procedure. Some of the results remain valid for arbitrary self-adjoint operators in $\mathcal{S}_T$, and this will be indicated explicitly.

\smallskip

We begin with the simplest situation, namely when both $Q$ and $I-Q$ are invertible. In this case, the defining relation of the class $\mathcal{S}_T$ shows that $T$ is similar to a self-adjoint operator, from which the existence of a non-trivial closed invariant subspace follows immediately.

\smallskip

\begin{prop}\label{thmqy(1-q)invertibles}
Let $T=H+iK\in\EL(\HH)$ where $H$ and $K$ are self-adjoint. Let $Q\in\mathcal{S}_T$ be a positive contraction distinct from $0$ and $I$. If both $Q$ and $I-Q$ are invertible, then $T$ has a non-trivial closed invariant subspace.
\end{prop}

\begin{proof}
Since $Q,(I-Q)$ are positive and invertible operators, the relation
$$
(I-Q)TQ=QT^{*}(I-Q)
$$
is equivalent to
$$
(I-Q)^{1/2}Q^{-1/2}TQ^{1/2}(I-Q)^{-1/2}
=
(I-Q)^{-1/2}Q^{1/2}T^{*}(I-Q)^{1/2}Q^{-1/2}.
$$
Thus, the operator
$$
S:=(I-Q)^{1/2}Q^{-1/2}TQ^{1/2}(I-Q)^{-1/2}
$$
is self-adjoint. Consequently, $T$ is similar to the self-adjoint operator $S$, and therefore admits a non-trivial closed invariant subspace.
\end{proof}

\smallskip

The next lemma shows that the existence of an eigenvalue of either $TQ$ or $QT^{*}$ already yields non-trivial closed invariant subspaces for $T$. 
Note that if $Q$ is a self-adjoint operator in $\ST$ then 
$$TQ=QT^{*}+2iQKQ.$$
In particular, $TQ$ is an essentially self-adjoint operator whenever $K$ is compact.

\begin{lemma}\label{lemma1}
Let $T=H+iK\in\EL(\HH)$, where $H$ and $K$ are self-adjoint and $K\ge0$ is compact, and let $Q\in\ST$ be a positive contraction different from $0$ and $I$. If either $TQ$ or $QT^*$ has an eigenvalue, then $T$ has a non-trivial closed invariant subspace. More precisely, one of the following holds:
\begin{enumerate}
\item $T$ has an eigenvalue;
\item $Q(I-Q)$ is not injective;
\item $T$ has a non-trivial closed reducing subspace contained in $\Ker K$.
\end{enumerate}
\end{lemma}

\begin{proof}
Suppose first that $\lambda\in\sigma_p(TQ)$, and let $x\neq0$ satisfy $TQx=\lambda x$. Hence
$$
(I-Q)TQx=\lambda(I-Q)x,
$$
 and 
$$
\langle (I-Q)TQx,x\rangle
=\lambda\langle (I-Q)x,x\rangle.
$$

\smallskip

If $\lambda\notin\mathbb R$, then the left-hand side is real since $Q\in\ST$, so
$$
\langle (I-Q)x,x\rangle=0.
$$
Since $I-Q\geq0$, it follows that $(I-Q)x=0$, that is, $Qx=x$. Consequently,
$$
Tx=TQx=\lambda x,
$$
and $T$ has an eigenvalue.

\smallskip

Assume now that $\lambda\in\mathbb R$. Since $K\geq0$, it follows that
$$
KQx=0
\quad\text{and}\quad
TQx=QT^{*}x=\lambda x.
$$
Let
$$
M=\Ker(QT^{*}-\lambda I),
$$
and let $y\in M$.  Notice $M= \Ker (TQ-\lambda I)$, so
\begin{equation}\label{invariat Q}
QT^{*}(I-Q)y=(I-Q)TQy=\lambda(I-Q)y,
\end{equation}
and
$$
QT^{*}\big((I-Q)TQy\big)
=\lambda QT^{*}(I-Q)y
=\lambda(I-Q)TQy.
$$
Thus 
$$
QT^{*}\big((I-Q)TQy\big)
=\lambda\big((I-Q)TQy\big),
$$
showing that $(I-Q)TQ(M)\subseteq M$. From \eqref{invariat Q},  $QM\subseteq M$, and therefore
$$
M\in\Lat((I-Q)TQ)\cap\Lat(Q).
$$
Hence, by the definition of $\ST$, either $M$ is reducing for $T$ or $Q(I-Q)$ is not injective. Moreover, $M\neq\HH$, since otherwise $QT^{*}=\lambda I$, which implies $KQ=0$, and the conclusion follows immediately.

\smallskip

Finally, suppose that $\lambda\in\sigma_p(QT^{*})$. If $\lambda\notin\mathbb R$, then 
$$
\overline{\lambda}\in
\sigma(TQ)\setminus\sigma_e(TQ)
\subseteq\sigma_p(TQ),
$$
so the first part of the proof applies. Therefore we may assume that $\lambda\in\mathbb R$. Then
$$
TQx=QT^{*}x=\lambda x,
\qquad
KQx=0,
$$
and the previous argument shows that
$$
M=\Ker(QT^{*}-\lambda I)
$$
is either a non-trivial reducing subspace for $T$ contained in $\Ker K$, or $Q(I-Q)$ is not injective.
\end{proof}

\medskip

Lemma \ref{lemma1} shows that if there exists a positive contraction $Q\in\ST$ such that
$$
\sigma_p(TQ)\cup\sigma_p(QT^*)\neq\emptyset,
$$
then $T$ already has a non-trivial closed invariant subspace. Therefore, when looking for invariant subspaces for $T$, we may assume that, for every positive contraction $Q\in\ST$,
\begin{equation}\label{conditions lemma1}
\sigma(TQ)=\sigma_e(TQ)
\quad\text{and}\quad
\sigma_p(TQ)=\emptyset.
\end{equation}

\medskip

Our next step is to associate with every self-adjoint operator $Q\in\mathcal{S}_T$ a naturally defined hyponormal operator. This construction will play a central role throughout the rest of the section.

\begin{lemma}\label{lemma2}
Let $T=H+iK\in\EL(\HH)$, where $H$ and $K$ are self-adjoint and $K\ge0$. Assume $Q\in\ST$ is a self-adjoint operator different from $0$ and $I$.
Then the operator
$$
R_Q=(I-Q)TQ-i(I-Q)
$$
is hyponormal.
\end{lemma}

\begin{proof}
Since $Q\in\mathcal{S}_T$, the operator $(I-Q)TQ$ is self-adjoint. Hence
$R_Q^*=(I-Q)TQ+i(I-Q)$. Therefore,
\[
R_Q^*R_Q-R_QR_Q^*
=2i\bigl((I-Q)(I-Q)TQ-(I-Q)TQ(I-Q)\bigr).
\]
Using
\[
(I-Q)TQ(I-Q)=(I-Q)(I-Q)TQ+2i\Delta_K,
\qquad
\Delta_K:=Q(I-Q)KQ(I-Q),
\]
we obtain
\[
R_Q^*R_Q-R_QR_Q^*
=2i(-2i\Delta_K)=4\Delta_K\geq0.
\]
Thus $R_Q$ is hyponormal.
\end{proof}

\begin{remark}
We remark that the assumption $Q\in\ST$ is essential as the following simple example shows. Consider
\[
\HH=\mathbb C^2,\qquad
Q=\begin{pmatrix}1&0\\0&0\end{pmatrix},\qquad
T=\begin{pmatrix}i&1\\1&i\end{pmatrix}.
\]
Then
\[
T=H+iK,
\]
where
\[
H=\begin{pmatrix}0&1\\1&0\end{pmatrix},
\qquad
K=I\ge0.
\]
Moreover,
\[
R_Q=(I-Q)TQ-i(I-Q)
=\begin{pmatrix}
0&0\\
1&-i
\end{pmatrix}.
\]
A direct computation yields
\[
R_Q^*R_Q-R_QR_Q^*
=
\begin{pmatrix}
1&-i\\
i&-1
\end{pmatrix}.
\]
Since
\[
\det\!\left(R_Q^*R_Q-R_QR_Q^*\right)
=-2<0,
\]
the self-adjoint matrix $R_Q^*R_Q-R_QR_Q^*$ is not positive semidefinite. Hence $R_Q$ is not hyponormal.
\end{remark}

The preceding lemma allows us to combine the construction with classical approximation results for self-adjoint operators. Weyl proved in \cite{weyl} that every self-adjoint operator is the sum of a diagonal operator and a compact operator. This result was refined by von Neumann \cite{vonneumannweyl}, who showed that the compact perturbation may always be chosen to be Hilbert--Schmidt.

Thus, every self-adjoint operator $Q\in\mathcal{S}_T$ admits a decomposition
$$
Q=D_Q+K_Q,
$$
where $D_Q$ is a self-adjoint diagonal operator and $K_Q$ is Hilbert--Schmidt. When the perturbation $K_Q$ is trace class, the associated hyponormal operators are necessarily normal.

\begin{cor}\label{Kqtraceclass}
Let $T=H+iK\in\EL(\HH)$, where $H$ and $K$ are self-adjoint and $K\ge0$. Assume $Q\in\ST$ is a self-adjoint operator different from $0$ and $I$. Suppose that
\[
Q=D_Q+K_Q,
\]
where $D_Q$ is a self-adjoint diagonal operator and $K_Q$ is trace class. Then the hyponormal operators $G_Q$ (with $Q$ arising from the Aronszajn--Smith procedure with $Q(I-Q)$ being injective) and $R_Q$ are normal and
\[
KQ(I-Q)=0.
\]
As a consequence, $T$ has non-trivial closed invariant subspaces and, if it is not a multiple of the identity and $Q(I-Q)\neq 0$, $T$ admits non-trivial closed hyperinvariant subspaces.
\end{cor}

\begin{proof}
Let $\{e_n\}_{n\in\mathbb N}$ be an orthonormal basis with respect to which $D_Q$ is diagonal. Since
\[
[R_Q^*,R_Q]=2i[A,K_Q] +2i [A,D_Q],
\]
where $A=(I-Q)TQ$, we have
\[
\langle [R_Q^*,R_Q]e_n,e_n\rangle
=2i\langle [A,K_Q]e_n,e_n\rangle,
\qquad n\in\mathbb N.
\]
Summing over $n$ yields
\[
\operatorname{tr}[R_Q^*,R_Q]
=
2i\,\operatorname{tr}[A,K_Q].
\]
Since $K_Q$ is trace class, the commutator $[A,K_Q]$ is trace class and has trace zero. Hence
\[
\operatorname{tr}[R_Q^*,R_Q]=0.
\]

As $R_Q$ is hyponormal, the positive operator $[R_Q^*,R_Q]$ has zero trace, and therefore
\[
[R_Q^*,R_Q]=0.
\]
Thus $R_Q$ is normal. The proof for $G_Q$ is identical.

Finally, by Lemmas~\ref{lemmahypog} and \ref{lemma2},
\[
[R_Q^*,R_Q]=4\Delta_K
\quad\text{and}\quad
[G_Q^*,G_Q]=4Q^{1/2}(I-Q)^{1/2}KQ^{1/2}(I-Q)^{1/2}.
\]
Since $R_Q$ and $G_Q$ are normal, it follows that $\Delta_K=0$, that is,
\[
Q(I-Q)KQ(I-Q)=0.
\]
Equivalently,
\[
KQ(I-Q)=0,
\]
as we claimed. 

Finally, from $KQ(I-Q)=0$, it follows that $(I-Q)TQ=HQ(I-Q)$, so $H$ commutes with $Q(I-Q)$. On one hand, if $Q(I-Q)=0$, then $Q$ is a non-trivial orthogonal projection onto a non-trivial closed invariant subspace of $T$. 
On the other, if $Q(I-Q)\neq 0$, let $M$ be the non-zero subspace 
$$M=\overline{Q(I-Q)\mathcal{H}}.$$  
In the case $M=\HH$, it follows $K=0$, so $T$ is self-adjoint. Clearly, $T$ admits non-trivial closed hyperinvariant subspaces by the spectral theorem (if it is not a multiple of the identity).

\noindent If $M\neq \HH$, then $M$ is a non-trivial closed reducing subspace of $T$ such that $M\subseteq \Ker K$. Once again, $T$ has non-trivial closed hyperinvariant subspaces whenever it is not a multiple of the identity by \cite[Theorem~1.4]{hyperinvariantdouglaspearcy}.
% \textcolor{red}{In the case $Q(I-Q)$ is injective,} it then follows \textcolor{red}{$K=0$ so}  $T$ has a non-trivial closed hyperinvariant subspace whenever it is not a multiple of the identity.
\end{proof}

The preceding corollary suggests that the normality of $R_Q$ is closely connected with the invariant subspace problem for $T$. The next theorem makes this relationship precise.

\begin{theorem}\label{invariant subspaces}
Let $T=H+iK\in\EL(\HH)$, where $H$ and $K$ are self-adjoint. Then $T$ has a non-trivial closed invariant subspace if and only if there exists a self-adjoint operator $Q\in\ST$, with $Q\neq0$ and $Q\neq I$, such that
$$
R_Q=(I-Q)TQ-i(I-Q)
$$
is normal. 
\end{theorem}

\begin{proof}
Suppose first that $T$ has a non-trivial closed invariant subspace $M$, and let $P$ denote the orthogonal projection onto $M$. Since $M$ is invariant under $T$, we have
\[
(I-P)TP=0.
\]
Hence $P\in\ST$, and the corresponding operator reduces to
\[
R_P=(I-P)TP-i(I-P)=-i(I-P),
\]
which is clearly normal.

Conversely, assume that there exists a self-adjoint operator $Q\in\ST$, with $Q\neq0$ and $Q\neq I$, such that $R_Q$ is normal. The normality of $R_Q$ is equivalent to the identity
\[
\Delta_K=0,
\]
% or, equivalently,
% \[
% KQ(I-Q)=0,
% \]
which implies that $T$ has non-trivial closed invariant subspaces.
\end{proof}

\medskip

The intertwining relation between $TQ$ and $QT^{*}$ extends the hyponormality of $R_Q$ to a larger family of operators obtained by applying polynomials with real coefficients to $TQ$.

\begin{lemma}\label{lemma3}
Let $T=H+iK\in\EL(\HH)$, where $H$ and $K$ are self-adjoint and $K\ge0$. Assume $Q\in\ST$ is a self-adjoint operator different from $0$ and $I$.
Then, for every polynomial $p_{\mathbb R}\in\mathbb R[z]$ with real coefficients, the operator
$$
R_Qp_{\mathbb R}(TQ)
$$
is hyponormal.
\end{lemma}

\begin{proof}
Since $p_{\mathbb R}$ has real coefficients, both $Ap_{\mathbb R}(TQ)$ and $(I-Q)p_{\mathbb R}(TQ)$ (with $A=(I-Q)TQ$) are self-adjoint operators. Hence
$$
[(R_Qp_{\mathbb R}(TQ))^{*},R_Qp_{\mathbb R}(TQ)]
=
-2i\,[Ap_{\mathbb R}(TQ),(I-Q)p_{\mathbb R}(TQ)].
$$

Using the intertwining relation established above, we obtain
\begin{align*}
Ap_{\mathbb R}(TQ)(I-Q)p_{\mathbb R}(TQ)
&=p_{\mathbb R}(QT^{*})A(I-Q)p_{\mathbb R}(TQ)\\
&=p_{\mathbb R}(QT^{*})(I-Q)Ap_{\mathbb R}(TQ)
+2i\,p_{\mathbb R}(QT^{*})\Delta_Kp_{\mathbb R}(TQ)\\
&=(I-Q)p_{\mathbb R}(TQ)Ap_{\mathbb R}(TQ)
+2i\,p_{\mathbb R}(QT^{*})\Delta_Kp_{\mathbb R}(TQ).
\end{align*}
Consequently,
$$
[(R_Qp_{\mathbb R}(TQ))^{*},R_Qp_{\mathbb R}(TQ)]
=
4\,p_{\mathbb R}(QT^{*})\Delta_Kp_{\mathbb R}(TQ).
$$
Since $K\geq0$, we have $\Delta_K\geq0$, and therefore
$$
[(R_Qp_{\mathbb R}(TQ))^{*},R_Qp_{\mathbb R}(TQ)]\geq0.
$$
Hence $R_Qp_{\mathbb R}(TQ)$ is hyponormal.
\end{proof}

The family introduced in the preceding lemma retains enough of the intertwining structure that the reducibility of one of its members already forces the reducibility of $T$, except possibly when $Q(I-Q)$ fails to be injective.

\begin{lemma}\label{lemma4}
Let $T=H+iK\in\EL(\HH)$, where $H$ and $K$ are self-adjoint and $K\geq0$ is compact, and let $Q\in\ST$ be a positive contraction different from $0$ and $I$. If there exists a non-zero polynomial $p_{\mathbb R}\in\mathbb{R}[z]$ such that
$$
R_Qp_{\mathbb R}(TQ)
$$
is reducible, then either $Q(I-Q)$ is not injective or $T$ is reducible. Consequently, $T$ has  non-trivial closed invariant subspaces.
\end{lemma}

\begin{proof}
    Assume there exists a non-trivial projection $P$ commuting with $R_Qp_\R(TQ)$ and denote $A=(I-Q)TQ$. Then it commutes with both $Ap_\R(TQ)$ and $(I-Q)p_\R(TQ)$. Then
    $$PAp_\R(TQ)=Ap_\R(TQ)P=QT^{*}(I-Q)p_\R(TQ)P=QT^{*}P(I-Q)p_\R(TQ).$$

    Since we can assume $p_\R(TQ)$ has dense range by Lemma \ref{lemma1} then it holds
    $$PQT^{*}(I-Q)=PA=QT^{*}P(I-Q)$$
    so either $I-Q$ is not injective or $PQT^{*}=QT^{*}P$. In this last case it holds $PTQ=TQP$ and $Pp_\R(TQ)=p_\R(TQ)P$.

    Then
    $$P(I-Q)p_\R(TQ)=(I-Q)p_\R(TQ)P=(I-Q)Pp_\R(TQ)$$
    so Lemma \ref{lemma1} implies $PQ=QP$.

    Similarly
    $$PAp_\R(TQ)=Ap_\R(TQ)P=APp_\R(TQ),$$
    and Lemma \ref{lemma1} implies $PA=AP$. Then either $Q(I-Q)$ is not injective or $PT=TP$. In both cases $T$ has a non-trivial closed invariant subspace.
\end{proof}

\smallskip

Note that, after excluding the case in which $Q(I-Q)$ is not injective, we may assume that every operator in the family
$$
\{R_Qp_{\mathbb R}(TQ):p_{\mathbb R}\in\mathbb R[z]\setminus\{0\}\}
$$
is irreducible. In particular, all these hyponormal operators are pure. The next result shows that, under the additional assumption that $Q(I-Q)$ is injective, the failure of purity yields not merely an invariant subspace, but a reducing subspace for $T$ contained in $\Ker K$.

\smallskip

\begin{theorem}\label{thmpreviothmconditionesST}
Let $T=H+iK\in\EL(\HH)$, where $H$ and $K$ are self-adjoint and $K\geq0$ is compact, and let $Q\in\ST$ be a positive contraction. Suppose there exists a non-zero polynomial $p_{\mathbb R}\in\mathbb R[z]$ such that
$$
R_Qp_{\mathbb R}(TQ)
$$
is not pure. Then either $Q(I-Q)$ is not injective or $T$ has a non-trivial closed reducing subspace contained in $\Ker K$. In particular, if $T$ is not a scalar multiple of the identity, then $T$ has a non-trivial closed hyperinvariant subspace.
\end{theorem}

\smallskip

\begin{proof}
Let $M$ be the reducing subspace of $R_Qp_{\mathbb R}(TQ)$ on which
$$
[(R_Qp_{\mathbb R}(TQ))^{*},R_Qp_{\mathbb R}(TQ)]
$$
vanishes. We may assume that $Q(I-Q)$ is injective, since otherwise there is nothing to prove.

\smallskip

By Lemma \ref{lemma3},
$$
[(R_Qp_{\mathbb R}(TQ))^{*},R_Qp_{\mathbb R}(TQ)]=
4p_{\mathbb R}(QT^{*})\Delta_Kp_{\mathbb R}(TQ),
$$
and therefore
$$
KQ(I-Q)p_{\mathbb R}(TQ)
$$
vanishes on $M$.

\smallskip

Suppose that $p_{\mathbb R}(TQ)$ is not injective or does not have dense range. Then either $TQ$ or $QT^{*}$ has a real eigenvalue (we showed in Lemma \ref{lemma1} that if  $TQ$ has a non--real eigenvalue then $I-Q$ is not injective and notice that if $QT^{*}$ has a non--real eigenvalue then so does $TQ$ since $TQ$ is essentially self--adjoint), and Lemma \ref{lemma1} yields a non-trivial closed reducing subspace of $T$ contained in $\Ker K$. Hence we may assume that $p_{\mathbb R}(TQ)$ is injective and has dense range. It follows that $(I-Q)p_{\mathbb R}(TQ)$ is also injective and has dense range. 

If $M=\HH$, we  have $K=0$ and $T$ has non--trivial hyperinvariant subspaces since it is self-adjoint. Hence, we may assume $M$ is non-trivial.

\smallskip

Since $M$ reduces $R_Qp_{\mathbb R}(TQ)$, it is invariant under both its real and imaginary parts. The imaginary part is
$$
-(I-Q)p_{\mathbb R}(TQ),
$$
so the relation
$$
KQ(I-Q)p_{\mathbb R}(TQ)|_M=0
$$
implies that $KQ$ vanishes on $M$.

\smallskip

Moreover, the real part of $R_Qp_{\mathbb R}(TQ)$ is
$$
(I-Q)p_{\mathbb R}(TQ)TQ,
$$
so $M$ is invariant under $TQ$ since $(I-Q)p_\R(TQ)$ is injective. Now, since $Q(I-Q)$ is injective the proof of Lemma \ref{lemma4} implies $M$ is reducing for $T$.

\smallskip

Finally, either $\Ker T\neq\{0\}$ or $T$ is injective. In the first case, $\Ker T$ is a closed invariant subspace for $T$, and since $K\ge0$, it is contained in $\Ker K$, so it is reducing for $T$. In the second case, the invariance of $M$ under $TQ$ and $M$ being reducing for $T$ imply that $M$ is invariant under $Q$. Since $KQ$ vanishes on $M$ and $Q$ is injective, we conclude that $K$ also vanishes on $M$. Thus $M$ is a non--trivial closed reducing subspace for $T$ contained in $\Ker K$.

\smallskip

The final assertion follows from the Douglas--Pearcy theorem \cite[Theorem 1.4]{hyperinvariantdouglaspearcy}.
\end{proof}

Combining Theorem \ref{thmpreviothmconditionesST} with Putnam's results recalled in Theorem \ref{thmputnam}, we obtain several spectral criteria that guarantee the existence of reducing subspaces for $T$.

\begin{theorem}\label{propiedadesQSTthm}
Let $T=H+iK\in\EL(\HH)$, where $H$ and $K$ are self-adjoint and $K\ge0$ is compact, and let $Q\in\ST$ be a positive contraction different from $0$ and $I$. Then the following statements hold.
\begin{enumerate}
    \item If $m_1(\sigma(Q))=0$ then $KQ(I-Q)=0$.

    \item If $Q(I-Q)$ is injective and there exists an open interval $I$ such that
    $$
    \sigma_e(Q)\cap I\neq\emptyset
    \quad\text{and}\quad
    m_1(\sigma_e(Q)\cap I)=0,
    $$
    then $T$ has a non-trivial closed reducing subspace contained in $\Ker K$.

    \item More generally, if there exists a non-zero polynomial $p_{\mathbb R}\in\mathbb R[z]$    such that
    $$
    m_1\bigl(\sigma((I-Q)p_{\mathbb R}(TQ))\bigr)=0,
    $$
    then
    $KQ(I-Q)p_{\mathbb R}(TQ)=0.$

    \item If $Q(I-Q)$ is injective and there exist an open interval $I$ and a non-zero polynomial $ p_{\mathbb R}\in\mathbb R[z]$
    such that
    $$
    \sigma_e((I-Q)p_{\mathbb R}(TQ))\cap I\neq\emptyset
    \quad\text{and}\quad
    m_1\bigl(\sigma_e((I-Q)p_{\mathbb R}(TQ))\cap I\bigr)=0,
    $$
    then $T$ has a non-trivial closed reducing subspace contained in $\Ker K$.
\end{enumerate}
In all cases, unless $T$ is a scalar multiple of the identity or $Q(I-Q)$ fails to be injective, $T$ admits a non-trivial closed hyperinvariant subspace. In case~\textup{(1)}, the weaker assumption that $Q(I-Q)\neq 0$ already suffices to guarantee the existence of such a subspace.
\end{theorem}

\smallskip

Before going further, we note that although Theorem \ref{propiedadesQSTthm} is closely related to Theorem \ref{propiedadesQSTthmPasnicu}, there are two important differences between them. First, the positive contractions $Q$ considered in Theorem \ref{propiedadesQSTthm} belong to a more general class than those appearing in Theorem \ref{propiedadesQSTthmPasnicu}. In particular, injectivity of $Q(I-Q)$ is  required neither in the construction of $R_Q$ nor in the first and third statements. Moreover, the operators $Q$ need not arise from the canonical Aronszajn--Smith procedure, but may instead be obtained through the more general construction described in \cite{clemgallard}. Theorem \ref{propiedadesQSTthm} also applies when $Q\in\mathcal{S}_T$ is an orthogonal projection, whereas Theorem \ref{propiedadesQSTthmPasnicu} is formulated under the assumption that $Q(I-Q)$ is injective.

\medskip

Second, the hypotheses in Theorem \ref{propiedadesQSTthm} are expressed in terms of $Q$ and the operators associated with it. By contrast, Theorem \ref{propiedadesQSTthmPasnicu} derives conclusions concerning both the invariant subspace problem and the positive contractions arising from the canonical Aronszajn--Smith procedure directly from spectral conditions on $T$.

\medskip

In summary, Theorem \ref{propiedadesQSTthm} applies in a substantially more general setting, whereas Theorem \ref{propiedadesQSTthmPasnicu} provides conclusions about $T$ and $Q$ directly from spectral properties of the original operator $T$. Likewise, Theorem \ref{propiedadesQSTthm} also allows us to describe the structure of certain self-adjoint operators in $\mathcal{S}_T$ when $K$ is injective, in analogy with Corollary \ref{corpropiedadesQSTthmPasnicu}.

\medskip

Finally, note that the final assertion of Theorem \ref{propiedadesQSTthm} follows upon applying \cite[Theorem 1.4]{hyperinvariantdouglaspearcy}.

% \begin{cor}
%     Let $T\in\EL(\HH)$ with $K\geq 0$ and let $Q\in\ST$ be self-adjoint different from $0$ and $I$. Let $\mathcal{M}_\R$ be the SOT-closed algebra generated by $TQ$. If there exists an operator $M\in\mathcal{M}$ with $m_2(\sigma_e(M))=0$, then $T$ has a non-trivial invariant subspace.
% \end{cor}
% \begin{proof}
%     Let $\{p_{n,\R}(z)\}_{n\in\N}$ be a sequence of real polynomials converging to $M$ in the strong operator topology. Given $x\in\HH$
%     $$(R_Qp_{n,\R}(TQ))^{*}x=R^{*}p_{n,\R}(TQ)x\rightarrow R^{*}Mx.$$

%     Since $\{(R_Qp_{n,\R}(TQ))^{*}\}_{n\in\N}$ converges to $(RM)^{*}$ in the weak operator topology, it follows $(RM)^{*}=R^{*}M$ and $\{(R_Qp_{n,\R}(TQ))\}_{n\in\N}$ converges to $(RM)^{*}$ in the strong operator topology. In particular, $RM$ is hyponormal, since it is the strong* limit of hyponormal operators.

%     Now, let $\lambda\in\sigma_{ap}(RM)$. If $\lambda\in\sigma_p(RM)$ with $\lambda=\lambda_1+i\lambda_2$ then $(I-Q)Mx=-\lambda_2 x$ and $\lambda_1x =AMx=QT^{*}(I-Q)Mx=-\lambda_2 QT^{*}x$ so either $\lambda_2 =0$ (and this would imply $\lambda_1=0$) or $-\frac{\lambda_1}{\lambda_2}\in\sigma_p(QT^{*})$ and the result follows from Lemma \ref{lemma1}. Then we can assume $\sigma_p(RM)\subseteq \{0\}$.

%     In the case $\lambda\in\sigma_{ap}(RM)\setminus\sigma_p(RM)$ then there exists a sequence of unit vectors converging weakly to $0$ and $\lim_n\|RMx_n-\lambda x_n\|=0$. Then
%     $$\lim_n\|AMx_n-\lambda_1x_n\|=0 \quad \lim_n\|(I-Q)Mx_n+\lambda_1x_n\|=0$$

% \end{proof}

\begin{rem}\label{KQ(I-Q)cero}
Note that, following the proof of Corollary \ref{Kqtraceclass}, the condition $KQ(I-Q)=0$ for some self--adjoint $Q\in\ST$ guarantees the existence of a non--trivial reducing subspace for $T$ contained in $\Ker K$ provided $Q$ is not an orthogonal projection. 
\end{rem}
Hence, the following Corollary can be deduced.

\begin{cor}\label{cor311}
Let $T=H+iK\in\EL(\HH)$, where $H$ and $K$ are self-adjoint and $K\ge0$. Then the following statements hold.
\begin{enumerate}
    \item Every self-adjoint operator $Q\in\ST$ satisfying $m_1(\sigma(Q))=0$ is an orthogonal projection provided $T$ has no non--trivial closed reducing subspace contained in $\Ker K$.

    \item Suppose that $T$ has no non-trivial closed reducing subspace contained in $\Ker K$. If $Q\in\ST$ is self-adjoint different from $0$ and $I$ and there exists an open interval $I$ such that
    $$
    \sigma_e(Q)\cap I\neq\emptyset
    \quad\text{and}\quad
    m_1(\sigma_e(Q)\cap I)=0,
    $$
    then $Q=P\oplus Q_1$,  where $P$ is a non-trivial orthogonal projection and $Q_1$ is self-adjoint. In particular, $Q$ has either $0$ or $1$ as an eigenvalue.
\end{enumerate}
\end{cor}

\smallskip

\begin{proof}
It suffices to prove the second statement, since the first follows immediately from Theorem \ref{propiedadesQSTthm} and Remark \ref{KQ(I-Q)cero}.

\smallskip

Note that if $\sigma_e(Q)\subsetneq\sigma(Q),$ then $Q$ has an eigenvalue. If this eigenvalue is different from $0$ and $1$, then Theorem~4.1 of \cite{clemgallard} yields a non-trivial closed reducing subspace of $T$ contained in $\Ker K$, contradicting the hypothesis. Therefore, every eigenvalue of $Q$ belongs to $\{0,1\}$ and we can assume $\sigma_e(Q)=\sigma(Q)$. Then, Theorem \ref{thmputnam} implies the existence of a non--trivial reducing subspace $M$ for $R_Q$ where $R_Q$ is normal. In the case $Q(I-Q)$ is injective, the same proof as in Theorem \ref{propiedadesQSTthm} would yield $T$ has a non--trivial reducing subspace contained in $\Ker K$. In particular $Q(I-Q)$ is not injective and the result holds.
\end{proof}

\subsection{A compact operator in the algebra generated by \texorpdfstring{$TQ$}{TQ}}

In this subsection, we study the closed algebra generated by $TQ$ when $T=H+iK$ where $H$ and $K$ are self-adjoint and $K\geq0$ is compact.

\smallskip

Let $Q\in\ST$ be a positive contraction different from $0$ and $I$. By Lemma \ref{lemma4}, unless $Q(I-Q)$ is not injective or $T$ already has a non-trivial closed invariant subspace, we may assume that
$R_Qp_{\mathbb R}(TQ)$ is an irreducible hyponormal operator for every polynomial $p_{\mathbb R}\in\mathbb R[z].$
Consequently, each of these operators is pure and therefore satisfies
$$
\|R_Qp_{\mathbb R}(TQ)\|
=
\|R_Qp_{\mathbb R}(TQ)\|_e
$$
by \cite[Corollary 3.2]{coburn}.

\smallskip

We use this norm equality to derive an invariant subspace criterion from the presence of compact operators in the closed algebra generated by $TQ$. More precisely, we show that if this algebra contains a non-zero compact operator, then either $Q(I-Q)$ is not injective or $T$ has a non-trivial closed reducing subspace contained in $\Ker K$.

\begin{theorem}\label{theorem1}
Let $T=H+iK\in\EL(\HH)$, where $H$ and $K$ are self-adjoint and $K\geq0$ is compact, and let $Q\in\ST$ be a positive contraction different from $0$ and $I$. If the closed algebra generated by $TQ$ contains a non-zero compact operator, then either $Q(I-Q)$ is not injective or $T$ has a non-trivial closed reducing subspace contained in $\Ker K$. In both cases, $T$ has non-trivial closed invariant subspaces.
\end{theorem}

\begin{proof}
Let $\{p_n\}_{n\in\mathbb N}\subset\mathbb C[z]$ be a sequence of polynomials such that
$$
p_n(TQ)\longrightarrow K_1,
$$
where $K_1\neq0$ is compact.

Since $TQ$ is essentially self-adjoint, for every polynomial
$
p(z)=\sum_{k=0}^m a_kz^k\in\mathbb C[z]
$
there exists a compact operator $S_p$ such that
$$
p(TQ)^*=\overline{p}(TQ)+S_p,
$$
where
$
\overline{p}(z)=\sum_{k=0}^m\overline{a_k}z^k.
$
Consequently,
$$
p_n(TQ)+\overline{p_n}(TQ)+S_{p_n}
\longrightarrow
K_1+K_1^*.
$$

Applying $R_Q$ gives
$$
R_Qp_{n,\mathbb R}(TQ)+R_QS_{p_n}
\longrightarrow
R_Q(K_1+K_1^*),
$$
where
$
p_{n,\mathbb R}(z)=p_n(z)+\overline{p_n}(z)\in\mathbb R[z].
$

Assume that $Q(I-Q)$ is injective and that $T$ has no non-trivial closed invariant subspace. By Theorem \ref{thmpreviothmconditionesST}, each operator
$$
R_Qp_{n,\mathbb R}(TQ)
$$
is a pure hyponormal operator, and therefore it is pure. Coburn's theorem then yields
$$
\|R_Qp_{n,\mathbb R}(TQ)\|
=
\|R_Qp_{n,\mathbb R}(TQ)\|_e.
$$
Since
$$
R_QS_{p_n}\in\mathcal K(\mathcal H),
$$
the preceding convergence implies
$$
\|R_Qp_{n,\mathbb R}(TQ)\|_e\longrightarrow0,
$$
and hence
$$
R_Qp_{n,\mathbb R}(TQ)\longrightarrow0.
$$

Similarly,
$$
\frac{1}{2i}\bigl(p_n(TQ)-p_n(TQ)^*\bigr)
\longrightarrow
\frac{1}{2i}(K_1-K_1^*),
$$
which, using the identity for $p_n(TQ)^*$, becomes
$$
q_{n,\mathbb R}(TQ)-\frac{1}{2i}S_{p_n}
\longrightarrow
\frac{1}{2i}(K_1-K_1^*),
$$
where
$$
q_{n,\mathbb R}(z)
=
\frac{1}{2i}\bigl(p_n(z)-\overline{p_n}(z)\bigr)
\in\mathbb R[z].
$$
Applying $R_Q$ and arguing exactly as above, we obtain
$$
R_Qq_{n,\mathbb R}(TQ)\longrightarrow0.
$$

Finally,
$$
p_n
=
\frac12\,p_{n,\mathbb R}
+
iq_{n,\mathbb R},
$$
so
$$
R_Qp_n(TQ)
=
\frac12R_Qp_{n,\mathbb R}(TQ)
+
iR_Qq_{n,\mathbb R}(TQ)
\longrightarrow0.
$$
Since $R_Q$ is bounded,
$$
R_QK_1
=
\lim_{n\to\infty}R_Qp_n(TQ)
=
0.
$$
Thus the range of $K_1$ is contained in $\Ker R_Q$, and hence $\Ker R_Q\neq\{0\}$ and this contradicts $I-Q$ being injective.
\end{proof}

\subsection{An asymptotic condition for $G_Q$ and $R_Q$ to be normal}

In this subsection we introduce the notion of an \textit{asymptotically-trace-class-}$\ST$ \textit{sequence} of self-adjoint operators. This notion provides a sufficient condition for the hyponormal operator $R_Q$, introduced above, to be normal. The proof relies on a result of Voiculescu concerning the trace of the self-commutator of almost hyponormal operators (see \cite[Proposition 3]{voiculescuhilbertschmidt}).

\begin{defi}
Let $T\in\EL(\HH)$. A sequence of self-adjoint operators $\{Q_n\}_{n\in\mathbb N}$ is called an \textit{asymptotically-trace-class-}$\ST$ \textit{sequence} if
$$
(I-Q_n)TQ_n-Q_nT^*(I-Q_n)\in\mathcal{C}_1(\HH),
\qquad n\in\mathbb N,
$$
and
$$
\|(I-Q_n)TQ_n-Q_nT^*(I-Q_n)\|_1\longrightarrow0.
$$
\end{defi}

Notice that every self-adjoint operator $Q\in\ST$ gives rise to an asymptotically-trace-class-$\ST$ sequence by taking
$Q_n=Q,$ for $n\in\mathbb N.$

\begin{prop}\label{propasympST}
Let $T=H+iK\in\EL(\HH)$, where $H$ and $K$ are self-adjoint and $K\geq0$. Let $\{Q_n\}_{n\in\mathbb N}$ be an asymptotically-trace-class-$\ST$ sequence of self-adjoint operators converging strongly to a self-adjoint operator $Q$ different from $0$ and $I$. For each $n\in\mathbb N$, let
$R_n=(I-Q_n)TQ_n-i(I-Q_n).$ Assume that there exists a sequence of Hilbert--Schmidt operators $\{X_n\}_{n\in\mathbb N}$ such that
$$
m_2(\sigma(R_n+X_n))=0,
\qquad n\in\mathbb N.
$$
Then $KQ(I-Q)=0$, and consequently, $T$ has non-trivial closed invariant subspaces. Moreover, $T$ has non-trivial closed hyperinvariant subspaces whenever it is not a multiple of the identity and $Q(I-Q)\neq 0$.
\end{prop}

\begin{proof}
Since $\{Q_n\}_{n\in\mathbb N}$ is an asymptotically-trace-class-$\ST$ sequence, for every $n\in\mathbb N$ there exists a trace-class operator $K_1^n$ such that
$$
TQ_n
=
Q_nT^*+2iQ_nKQ_n+K_1^n,
$$
with
$
\|K_1^n\|_1\longrightarrow0.$

Set $A_n=(I-Q_n)TQ_n.$ Using the above identity, we obtain
\begin{align*}
A_n
%&=(I-Q_n)\bigl(Q_nT^*+2iQ_nKQ_n+K_1^n\bigr) \\
&=Q_nT^*(I-Q_n)+K_1^n \\
&=TQ_n(I-Q_n)-2iQ_nKQ_n(I-Q_n)+K_1^nQ_n.
\end{align*}
Hence
$$
(I-Q_n)A_n
=
A_n(I-Q_n)-2i\Delta_{n,K}+(I-Q_n)K_1^nQ_n,
$$
where
$$
\Delta_{n,K}
=
Q_n(I-Q_n)KQ_n(I-Q_n).
$$

Since $R_n=A_n-i(I-Q_n),$ a direct computation shows that
$$
[R_n^*,R_n]
=
4\Delta_{n,K}+K_2^n,
$$
where
$$K_2^n
=
[A_n^*,K_1^n]
+i[K_1^n,(I-Q_n)]
+2i(I-Q_n)K_1^nQ_n
\in\mathcal C_1(\mathcal H).
$$

By the hypothesis on the operators $X_n$, Voiculescu's theorem (\cite{hadwinnordgren,voiculescuhilbertschmidt}) yields
$$
\operatorname{tr}[R_n^*,R_n]\le0.
$$
Since $\Delta_{n,K}\ge0$, we obtain
$$
0
\le
4\operatorname{tr}(\Delta_{n,K})
\le
-\operatorname{tr}(K_2^n).
$$
Because $\|K_1^n\|_1\to0$, every term defining $K_2^n$ converges to zero in trace norm. Consequently,
$$
\operatorname{tr}(\Delta_{n,K})
\longrightarrow0.
$$

Finally,
$$
\operatorname{tr}(\Delta_{n,K})
=
\sum_{j=1}^\infty
\|K^{1/2}Q_n(I-Q_n)e_j\|^2,
$$
where $\{e_j\}_{j\in\mathbb N}$ is an orthonormal basis of $\mathcal H$. Hence, for every fixed $j$,
$$
\|KQ_n(I-Q_n)e_j\|
\longrightarrow0.
$$
Since $Q_n\to Q$ strongly,
$$
Q_n(I-Q_n)
\longrightarrow
Q(I-Q)
$$
strongly, and therefore
$$
KQ(I-Q)e_j=0,
\qquad j\in\mathbb N.
$$
It follows that
$$
KQ(I-Q)=0.
$$
The last part of the statement follows as in the proof of Corollary \ref{Kqtraceclass}.
% Theorem \ref{thmpreviothmconditionesST}
\end{proof}

The key feature of the Aronszajn--Smith procedure is that the positive contraction $Q$ need not be an orthogonal projection. In fact, it is straightforward to verify that $Q$ is an orthogonal projection if and only if the sequence $\{Q_n\}_{n\in\mathbb N}$ produced by the Aronszajn--Smith procedure converges to $Q$ in the strong operator topology. For operators $T\in\EL(\HH)$ with compact imaginary part, however, the conclusion
$$
KQ(I-Q)=0
$$
can be obtained under a considerably weaker assumption. Namely, it suffices that $Q$ be the strong operator topology limit of a suitable sequence of self-adjoint operators with finite spectrum, without requiring the $Q_n$ to be orthogonal projections. This observation is summarized in the following corollary.

\begin{cor}
Let $T=H+iK\in\EL(\HH)$, where $H$ and $K$ are self-adjoint and $K\geq0$ is compact. Let $\{Q_n\}_{n\in\mathbb N}$ be an asymptotically-trace-class-$\ST$ sequence of self-adjoint operators converging strongly to a self-adjoint operator $Q$ different from $0$ and $I$. Assume that $\sigma(Q_n)$ is finite for every $n\in\mathbb N$. Then
$$
KQ(I-Q)=0.
$$
Consequently, both $R_Q$ and $G_Q$ are normal. In particular, either $Q$ is an orthogonal projection or $T$ has non-trivial closed hyperinvariant subspaces if it is not a multiple of the identity. In any case, $T$ has non-trivial closed invariant subspaces.

% $K=0$ or $Q(I-Q)$ is not injective and, $T$ has non-trivial closed invariant subspaces.
\end{cor}

\begin{proof}
For each $n\in\mathbb N$, set
$$
R_n=(I-Q_n)TQ_n-i(I-Q_n).
$$
Since $Q_n$ has finite spectrum, $R_n$ is essentially normal and
$$
\sigma_e(R_n)
\subset
L_1\cup\cdots\cup L_r,
$$
where
$$
L_j=\mathbb R\times\{-i(1-a_j)\},
\qquad
\sigma_e(Q_n)=\{a_1,\ldots,a_r\}.
$$
Moreover, every point of $\partial\sigma(R_n)$ is either isolated or belongs to $\sigma_e(R_n)$. Hence
$$
\sigma(R_n)\setminus\bigcup_{j=1}^rL_j
$$
is a countable set of isolated points, and therefore
$$
m_2(\sigma(R_n))=0.
$$
Thus Proposition \ref{propasympST} applies (with $X_n=0$), yielding
$$
KQ(I-Q)=0.
$$
The normality of $R_Q$ and $G_Q$ as well as the discussion about the invariant subspaces of $T$ now follow as in Corollary \ref{Kqtraceclass}.
% Finally, if $Q(I-Q)$ is injective, then $KQ(I-Q)=0$ implies $K=0$.
\end{proof}

Notice that every positive contraction can be approximated in the strong operator topology by positive contractions with finite spectrum. For instance, if $\{P_n\}_{n\in\mathbb N}$ is a sequence of finite-rank orthogonal projections converging strongly to the identity, then
$$
Q_n=P_nQP_n
$$
is a sequence of positive contractions with finite spectrum satisfying
$$
Q_n\longrightarrow Q
$$
in the strong operator topology.

Consequently, the previous corollary shows that it is enough to verify the asymptotic trace-class condition
% $$
% \|(I-P_nQP_n)TP_nQP_n-P_nQP_nT^*(I-P_nQP_n)\|_1
% $$
$$
\|TP_nQP_n-P_nQP_nT^{*}-2iP_nQP_nKP_nQP_n\|_1
\longrightarrow 0
\qquad(n\to\infty)
$$
to conclude that
$$
KQ(I-Q)=0.
$$
Hence, both $R_Q$ and $G_Q$ are normal and $T$ has a non-trivial closed invariant subspace. In particular, if $K$ is injective, then
$$
Q(I-Q)=0,
$$
so $Q$ is an orthogonal projection.

\section{Positive contractions with disconnected spectrum in $\ST$}
% \section{Disconnected \texorpdfstring{$\sigma(Q)$}{sigma(Q)}}
%Given an operator $T\in\EL(\HH)$, the class $\ST$ turns to be a way to study the existence of non-trivial invariant subspaces. In particular, $T$ has a non-trivial invariant subspaces if and only if there exists a self-adjoint operator $Q\in\ST$ different from $0$ and $I$ such that either $\Ker Q\neq \{0\}$ or $\Ker (I-Q)\neq \{0\}$ (that is, $\Ker Q(I-Q)\neq \{0\}$). Foiaş, Hamid, Onica and Pearcy studied in \cite{hamidonica} the case when the positive contraction $Q$ obtained through the Aronszajn-Smith procedure (that can be consulted in \cite[Lemma 5.2]{radjavi}) has an eigenvalue $\lambda\in (0,1)$ and $K\geq 0$. Here we study more general conditions on this operator $Q$ so we can ensure the existence of non-trivial invariant subspaces for $T$.

Theorems \ref{propiedadesQSTthm} and \ref{propiedadesQSTthmPasnicu} establish the existence of non-trivial closed invariant subspaces for $T$ under suitable measure-theoretic assumptions on the spectrum of a positive contraction $Q\in\ST$. A natural question is whether analogous conclusions can be obtained under the purely topological assumption that $\sigma(Q)$ is disconnected.

\smallskip

Notice that this setting includes, in particular, all non-trivial spectra of Lebesgue measure zero except for the degenerate case in which $\sigma(Q)$ consists of a single point. Indeed, if
$
\sigma(Q)=\{\lambda\},
$
then
$
Q=\lambda I,
$
where $0<\lambda<1$. Since $Q\in\ST$, it follows that
$
TQ=QT^*,
$
and therefore
$
T=T^*.
$
Hence, in this case, $T$ is self-adjoint.

\smallskip
First, we establish a relation between the approximate point spectrum of $R_Q$ and that of the self-adjoint part $H$.  As an application, we will obtain an analogue of Theorem \ref{propiedadesQSTthmPasnicu}, replacing the measure-theoretic assumptions considered there with the topological assumption that $\sigma(Q)$ is disconnected.

\begin{lemma}\label{lemmasigmaapR}
Let $T=H+iK\in\EL(\HH)$, where $H$ and $K$ are self-adjoint and $K\geq0$, and let $Q\in\ST$ be a positive contraction different from $0$ and the identity $I$. If
$$
\lambda=\lambda_1+i\lambda_2
$$
is an approximate eigenvalue of $R_Q$, then
$$
\lambda_1=-\mu\,\lambda_2(1+\lambda_2)
$$
for some approximate eigenvalue $\mu$ of $H$.
\end{lemma}

\begin{proof}
Let us first assume that

$$
\lambda_2\neq0,-1.
$$
Let $\{x_n\}_{n\in\mathbb N}$ be a sequence of unit approximate eigenvectors of $R_Q$ associated with $\lambda$. Then
\begin{align*}
\|(I-Q)x_n+\lambda_2x_n\|&\longrightarrow0,\\
\|(I-Q)TQx_n-\lambda_1x_n\|&\longrightarrow0.
\end{align*}

Since $K\geq0$ and
$$
\|[R_Q^*,R_Q]x_n\|\longrightarrow0,
$$
we have
$$
KQ(I-Q)x_n\longrightarrow0.
$$
Using the identity
$$
(I-Q)TQ=TQ(I-Q)-2iQKQ(I-Q),
$$
it follows that
$$
\|HQ(I-Q)x_n-\lambda_1x_n\|
\longrightarrow0.
$$
Combining this with the first convergence yields
$$
\|-\lambda_2(1+\lambda_2)Hx_n-\lambda_1x_n\|
\longrightarrow0.
$$
Since $\lambda_2(1+\lambda_2)\neq0$, we conclude that
$$
\left\|
Hx_n+\frac{\lambda_1}{\lambda_2(1+\lambda_2)}x_n
\right\|
\longrightarrow0.
$$
Hence
$$
-\frac{\lambda_1}{\lambda_2(1+\lambda_2)}
$$
is an approximate eigenvalue of $H$. Finally, notice that if $\lambda_2\in\{-1,0\}$, then automatically $\lambda_1=0$ and the expression of the statement trivially holds. This completes the proof.
\end{proof}

The previous lemma allows us to transfer measure-theoretic properties of the essential spectrum of $T$ to the approximate point spectrum of $R_Q$. As a first application, we obtain the following analogue of Theorem \ref{propiedadesQSTthmPasnicu} under the assumption that $\sigma(Q)$ is disconnected.

\begin{theorem}\label{thmRnopurosimedidanula}
Let $T=H+iK\in\EL(\HH)$, where $H$ and $K$ are self-adjoint and $K\geq0$. Assume $Q\in\ST$ is a positive contraction with disconnected spectrum. If
$$
m_1(\sigma_e(H))=0,
$$
then $R_Q$ is normal.
\end{theorem}

\begin{proof}
% We will show that there exists an open ball $B\subset\mathbb C$ such that
% $$
% \sigma(R_Q)\cap B\neq\emptyset
% \quad\text{and}\quad
% m_2\bigl(\sigma(R_Q)\cap B\bigr)=0.
% $$
% Since the spectrum of a pure hyponormal operator has positive planar measure in every non-empty open subset that it meets, this will imply that $R_Q$ is not pure.

Let $\lambda=\lambda_1+i\lambda_2\in\sigma(R_Q)$ not isolated, where $\lambda_2\neq0,-1$. Since $\sigma(Q)$ is disconnected, there exist
$0\leq a\leq b<c\leq d\leq1$ such that
$$
\sigma(-(I-Q))
\subseteq
[-d,-c]\cup[-b,-a],
$$
and both intersections
$$
\sigma(-(I-Q))\cap[-d,-c]
\quad\text{and}\quad
\sigma(-(I-Q))\cap[-b,-a]
$$
are non-empty. Consequently,
$\lambda_2\in[-d,-c]\cup[-b,-a].$

Defining 
$$\alpha=\frac{-\lambda_1}{\lambda_2(1+\lambda_2)}$$
we have
$\lambda_1=-\alpha\lambda_2(1+\lambda_2)$.
 
 We claim that
$$
\alpha\in\sigma_e(H).
$$
Without loss of generality, assume that
$\lambda_2\in[-b,-a].$
Define
$$
s_\lambda
=
\min\bigl\{
s\in[-b,-a]:
-\alpha s(1+s)+is\in\sigma(R_Q)
\bigr\}.
$$
Since
$
-1<s_\lambda<0,
$
the point
$$
-\alpha s_\lambda(1+s_\lambda)+is_\lambda
$$
belongs to
$$
\partial\sigma(R_Q)\subseteq\sigma_{ap}(R_Q).
$$

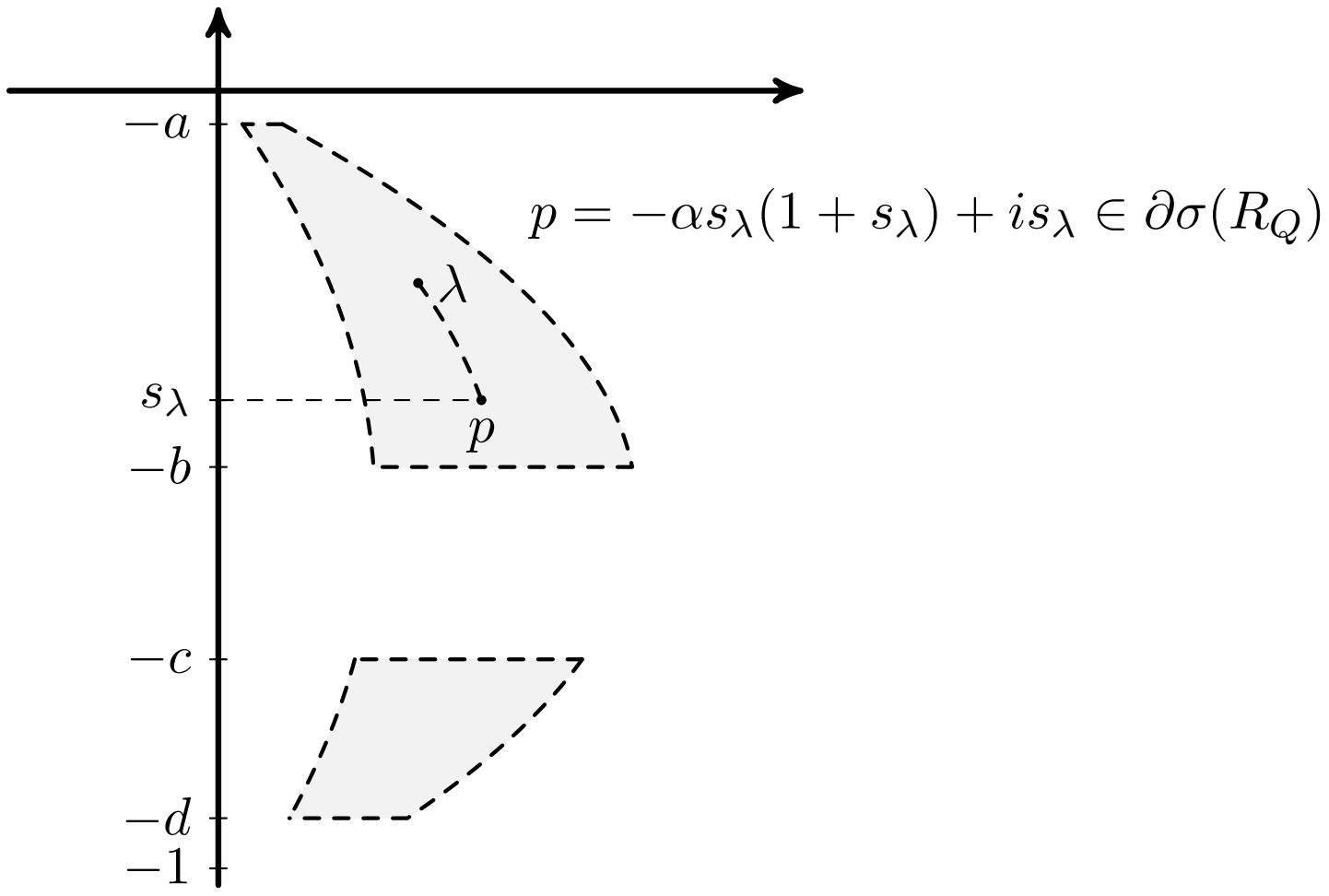
\begin{figure}[H]\label{fig1}
\begin{center}
\hspace{30mm}
\begin{tikzpicture}[scale=6,line cap=round,line join=round]

%-------------------------------------------------
% Parámetros
%-------------------------------------------------
\def\a{0.04}
\def\l{0.23}
\def\s{0.37}
\def\b{0.45}
\def\c{0.68}
\def\d{0.87}

% x=-y(1+y)
\def\L(#1){2*(#1)*(1-(#1))}
% x=-1/4 y(1+y)
\def\R(#1){0.75*(#1)*(1-(#1))}

\def\F(#1){1.35*(#1)*(1-(#1))}

%-------------------------------------------------
% Ejes
%-------------------------------------------------
\draw[very thick,->] (-0.25,0)--(0.7,0);
\draw[very thick,->] (0,-0.95)--(0,0.1);

%-------------------------------------------------
% Marcas del eje imaginario
%-------------------------------------------------
\foreach \y/\lab in {
-\a/$-a$,
-\b/$-b$,
-\c/$-c$,
-\d/$-d$,
-\s/$s_\lambda$,
-0.93/$-1$
}{
   \draw (-0.01,\y)--(0.01,\y);
   \node[left] at (-0.01,\y){\lab};
}

%-------------------------------------------------
% Región superior
%-------------------------------------------------
\filldraw[gray!10]
plot[smooth,domain=\a:\b,samples=100]
({\R(\x)},{-\x})
--
plot[smooth,domain=\b:\a,samples=100]
({\L(\x)},{-\x})
--cycle;

\draw[dashed,thick]
plot[smooth,domain=\a:\b,samples=100]
({\R(\x)},{-\x});

\draw[dashed,thick]
plot[smooth,domain=\a:\b,samples=100]
({\L(\x)},{-\x});

\draw[dashed,thick]
({\L(\b)},-\b)--({\R(\b)},-\b);

\draw[dashed,thick]
({\L(\a)},-\a)--({\R(\a)},-\a);

%-------------------------------------------------
% Región inferior
%-------------------------------------------------
\filldraw[gray!10]
plot[smooth,domain=\c:\d,samples=100]
({\L(\x)},{-\x})
--
plot[smooth,domain=\d:\c,samples=100]
({\R(\x)},{-\x})
--cycle;

--

\draw[dashed,thick]
plot[smooth,domain=\c:\d,samples=100]
({\L(\x)},{-\x});

\draw[dashed,thick]
plot[smooth,domain=\c:\d,samples=100]
({\R(\x)},{-\x});

\draw[dashed,thick]
({\L(\c)},-\c)--({\R(\c)},-\c);

\draw[dashed,thick]
({\L(\d)},-\d)--({\R(\d)},-\d);

%-------------------------------------------------
% Punto p
%-------------------------------------------------
\coordinate (P) at ({\F(\s)},-\s);

\fill (P) circle (0.006);
\draw[dashed] (0,-\s)--(P);

\node[below] at (P) {$p$};

%-------------------------------------------------
% Punto lambda
%-------------------------------------------------
\coordinate (P) at ({\F(\l)},-\l);

\fill (P) circle (0.006);

\node[right] at (P) {$\lambda$};

%-------------------------------------------------
% Unir p y lambda
%-------------------------------------------------
\draw[dashed,thick]
plot[smooth,domain=\l:\s,samples=100]
({\F(\x)},{-\x});

%-------------------------------------------------
% Fórmula
%-------------------------------------------------
\node[right] at (0.35,-0.15)
{$p=-\alpha s_\lambda(1+s_\lambda)+is_\lambda\in\partial\sigma(R_Q)$};
\end{tikzpicture}
\caption{Spectrum of $R_Q$}
\end{center}
\end{figure}
Applying Lemma \ref{lemmasigmaapR} and assuming the new point is not isolated, we obtain a sequence of unit vectors $\{x_n\}$ converging weakly to $0$ such that
$$
\|Hx_n-\alpha x_n\|\longrightarrow0.
$$
Hence $H-\alpha I$ is not Fredholm, and therefore
$\alpha\in\sigma_e(H)$.

It follows then that
$$
\sigma(R_Q)\setminus\left\{\lamdba\in\C:\Impart \lambda\in\{-1,0\}\right\}
\subseteq
\left\{
-\alpha s(1+s)+is:
\alpha\in\sigma_e(H), s\in [-1,0]\right\} \cup W,$$
where $W$ is a countable collection of isolated points.

Since any $\lambda=\lambda_1+i\lambda_2\in\sigma(R_Q)$ with $\lambda_2\in\{-1,0\}$ verifies $\lambda\in\partial\sigma(R_Q)\subseteq\sigma_{ap}(R_Q)$ and $\lambda_1=0$, it holds
$$\sigma(R_Q)
\subseteq
\left\{
-\alpha s(1+s)+is:
\alpha\in\sigma_e(H), s\in [-1,0]\right\}\cup W.$$

Since
$$
m_1(\sigma_e(H))=0,
$$
the right-hand side has planar Lebesgue measure zero and Theorem \ref{thmputnam} gives the result.
\end{proof}

The previous theorem shows that, when the imaginary part of $T$ is compact and the essential spectrum of $T$ has Lebesgue measure zero, every positive contraction in $\ST$ with disconnected spectrum gives rise to a normal operator $R_Q$. This immediately yields the following consequence.

\begin{cor}
Let $T=H+iK\in\EL(\HH)$, where $H$ and $K$ are self-adjoint and $K\geq0$ is compact. Assume that
$m_1(\sigma_e(T))=0.$ If $Q\in\ST$ is a positive contraction with disconnected spectrum, then $
KQ(I-Q)=0.$ Hence, both $R_Q$ and $G_Q$ (in this last case with $Q$ arising from the Aronszajn--Smith procedure with $Q(I-Q)$ being injective) are normal and,  if  $T$ has no non--trivial closed reducing subspace contained in $\Ker K$, $Q$ is indeed an orthogonal projection. Consequently, $T$ has non-trivial closed invariant subspaces.
\end{cor}

\begin{proof}
By Theorem \ref{thmRnopurosimedidanula}, the operator $R_Q$ is normal and
% Since $R_Q$ is hyponormal, its spectrum satisfies
% $$
% \sigma(R_Q)
% \subseteq
% \{0,-i\}\cup S_1\cup S_2,
% $$
% where $S_1$ consists of isolated points and
% $$
% S_2
% \subseteq
% \{-hs(1+s)+is:\,h\in\sigma_e(T),\ s\neq0,-1\}.
% $$
% Because $
% m_1(\sigma_e(T))=0,$ it follows that $
% m_2(\sigma(R_Q))=0.
% $
% Hence Theorem \ref{thmputnam} (or equivalently, the normality criterion established in Section~3) implies that
$KQ(I-Q)=0.$ Therefore $R_Q$ and $G_Q$ are normal. Finally, if $T$ has no non--trivial closed reducing subspace contained in $\Ker K$, the condition $KQ(I-Q)=0$ implies $Q(I-Q)=0$ (as we pointed out in Remark \ref{KQ(I-Q)cero}), so $Q$ is an orthogonal projection.
\end{proof}

The following normalization preserves the classes $\ST$, the lattice of invariant and reducing subspaces (this last lattice denoted by $\Red (T)$), and the spectral properties needed in the sequel.

\begin{lemma}\label{lemma10barra}
Let $T=H+iK\in\EL(\HH)$, where $H\neq0$, $H$ and $K$ are self-adjoint, and $K$ is compact. Let $Q\in\ST$ be a positive contraction different from $0$ and $I$. For $\varepsilon>0$, define
$$
T_\varepsilon
:=
I+\frac{\varepsilon}{2\|H\|}
\bigl(T+\|H\|I\bigr)
=
H_\varepsilon+iK_\varepsilon.
$$
Then the following statements hold.

\begin{enumerate}
 \item The real and imaginary parts of $T_\varepsilon$ are given by
     $$H_\varepsilon = \frac{\varepsilon}{2}\left(\frac{H}{\|H\|}+I\right)+I \qquad K_\varepsilon =\frac{\varepsilon}{2\|H \|}K$$
    \item $Q\in\mathcal S_{T_\varepsilon}$, $\Lat (T_\varepsilon)=\Lat (T)$, $\Red (T_\varepsilon)=\Red (T),$ and
    $$
    \sigma_p(T_\varepsilon)
    =
    \left\{
    1+\frac{\varepsilon}{2\|H\|}
    (\lambda+\|H\|):
    \lambda\in\sigma_p(T)
    \right\}.
    $$

    \item $T_\varepsilon Q$ is essentially self--adjoint and the essential spectrum satisfies
    $$
    \sigma_e(T_\varepsilon)
    =
    \sigma_e(H_\varepsilon)
    \subseteq
    [1,1+\varepsilon].
    $$

    \item Let
    $
    A_\varepsilon=(I-Q)T_\varepsilon Q,$ and $
    R_{Q,\varepsilon}
    =
    A_\varepsilon-i(I-Q).
    $
    Then,  if $K\geq 0$, for every polynomial
    $
    p_{\mathbb R}\in\mathbb R[z],
    $
    the operator
    $$
    R_{Q,\varepsilon}p_{\mathbb R}(T_\varepsilon Q)
    $$
    is hyponormal.

    \item If $K\geq 0$ and
    $ 
    R_{Q,\varepsilon}p_{\mathbb R}(T_\varepsilon Q)
    $
    is reducible for some non-zero
    $
    p_{\mathbb R}\in\mathbb R[z],
    $
    then $T$ has  non-trivial closed invariant subspaces.

    \item If $K\geq 0$, $Q(I-Q)$ is injective and
    $
    R_{Q,\varepsilon}p_{\mathbb R}(T_\varepsilon Q)
    $
    is not pure for some non-zero
    $
    p_{\mathbb R}\in\mathbb R[z],
    $
    then $T$ has a non-trivial closed reducing subspace contained in $\Ker K$. Consequently, unless $T$ is a scalar multiple of the identity, $T$ has a non-trivial closed hyperinvariant subspace.
\end{enumerate}
\end{lemma}

\begin{proof}
All the stated properties are immediate from the definition of $T_\varepsilon$. For the description of its essential spectrum, note that since $K$ is compact
$$
\sigma_e(T)=\sigma_e(H)\subseteq[-\|H\|,\|H\|].
$$
Therefore,
$$\sigma_e(T_\varepsilon)
=
\sigma_e\left(
I+\frac{\varepsilon}{2\|H\|}
(H+\|H\|I)
\right)
\subseteq
[1,1+\varepsilon].
$$
The remaining assertions follow directly from Lemma \ref{lemma4} and Theorem \ref{thmpreviothmconditionesST} applied to the operator $T_\varepsilon$.
\end{proof}

\medskip

\begin{theorem}\label{theorem2}
Let $T=H+iK\in\EL(\HH)$, where $H\neq0$, $H$ and $K$ are self-adjoint with $K$ compact. Let $Q\in\ST$ be a positive contraction different from $0$ and $I$ such that
$\sigma(Q)=\sigma_e(Q)$ is disconnected. Then, for every sufficiently small $\varepsilon>0$, the essential spectrum of $T_\varepsilon Q$ is disconnected.
\end{theorem}

\begin{proof}
Throughout the proof, we assume that
$\sigma(Q)\subseteq[a,b]\cup[c,d],
$
where
$
0\leq a\leq b<c\leq d\leq1,
$
and
$$
\sigma(Q)\cap[a,b]\neq\emptyset,
\qquad
\sigma(Q)\cap[c,d]\neq\emptyset.
$$
Choose $\varepsilon>0$ such that
$
\varepsilon<\frac{c}{b}-1,
$
where, in the case $b=0$, any $\varepsilon>0$ may be taken. By Lemma \ref{lemma10barra},
$$
\sigma_e(T_\varepsilon)
\subseteq
[1,1+\varepsilon],
$$
and therefore
$$
\sigma_e(T_\varepsilon Q)
\subseteq
\sigma_e(T_\varepsilon)\sigma_e(Q)
\subseteq
[a,b(1+\varepsilon)]\cup[c,d(1+\varepsilon)]
$$
where we have used that $T_\varepsilon$ and $Q$ essentially commute.

Suppose, to the contrary, that there exists a sequence
$
\{\varepsilon_n\}_{n\in\mathbb N}$ with
$\varepsilon_n\downarrow0,$
such that $\sigma_e(T_{\varepsilon_n}Q)$ is connected for every $n$. Passing to a subsequence if necessary, we may assume that
$
\varepsilon_n<\frac{c}{b}-1,$ for $n\in\mathbb N.
$
Since
$
b(1+\varepsilon_n)<c,
$
the preceding inclusion implies that, for every $n$,
either
$$
\sigma_e(T_{\varepsilon_n}Q)
\subseteq
[a,b(1+\varepsilon_n)],
$$
or
$$
\sigma_e(T_{\varepsilon_n}Q)
\subseteq
[c,d(1+\varepsilon_n)].
$$

We distinguish two cases.

\begin{enumerate}
\item Suppose that
$
\sigma_e(T_{\varepsilon_{n_k}}Q)
\subseteq
[a,b(1+\varepsilon_{n_k})]
$
for infinitely many indices $n_k$. Since
$$
T_{\varepsilon_{n_k}}
\longrightarrow
I
$$
in norm as $\varepsilon_{n_k}\to0$, we obtain that the essential radius of $T_{\varepsilon_{n_k}}Q$ satisfies
$$
r_e(T_{\varepsilon_{n_k}}Q)
=
\|T_{\varepsilon_{n_k}}Q\|_e
\longrightarrow
\|Q\|_e
=
\|Q\|.
$$
Hence
$\|Q\|\leq b,$
contradicting the assumption that
$
\sigma(Q)\cap[c,d]\neq\emptyset.
$

\item Suppose that
$
\sigma_e(T_{\varepsilon_{n_k}}Q)
\subseteq
[c,d(1+\varepsilon_{n_k})]
$
for infinitely many indices $n_k$. Then $T_{\varepsilon_{n_k}}Q$ is essentially invertible for every $k$. Since
$
\sigma(Q)=\sigma_e(Q),
$
it follows that $Q$ is invertible. Moreover,
$$
\sigma_e\!\left((T_{\varepsilon_{n_k}}Q)^{-1}\right)
\subseteq
\left[
\frac{1}{d(1+\varepsilon_{n_k})},
\frac{1}{c}
\right],
$$
so that
$$
r_e\!\left((T_{\varepsilon_{n_k}}Q)^{-1}\right)
\leq
\frac{1}{c}.
$$
Using again that
$
T_{\varepsilon_{n_k}}\longrightarrow I,
$
we obtain
\begin{align*}
    \|Q^{-1}\|
=
r(Q^{-1})&=r_e(Q^{-1})=\|Q^{-1}\|_e=\lim_k\|(T_{\varepsilon_{n_k}}Q)^{-1}\|_e\\&=\lim_k
r_e\!\left((T_{\varepsilon_{n_k}}Q)^{-1}\right)
\leq
\frac{1}{c}.
\end{align*}

On the other hand,
$$
\sigma(Q^{-1})
=
\sigma(Q)^{-1}
\subseteq
\left[\frac1d,\frac1c\right]
\cup
\left[\frac1b,\frac1a\right],
$$
with
$$
\sigma(Q^{-1})
\cap
\left[\frac1b,\frac1a\right]
\neq
\emptyset.
$$
Hence
$$
\frac1c
<
\frac1b
\leq
\|Q^{-1}\|,
$$
a contradiction.
\end{enumerate}
The proof is complete.
\end{proof}

\begin{cor}\label{cor4}
Let $T=H+iK\in\EL(\HH)$, where $H\neq0$, $H$ and $K$ are self-adjoint, and $K\geq0$ is compact. Let $Q\in\ST$ be a positive contraction different from $0$ and $I$ with disconnected spectrum. Suppose that there exists a sequence $\{\varepsilon_n\}_{n\in\mathbb N}$ of positive numbers converging to $0$ such that, for every $n\in\mathbb N$, the essential spectrum of $T_{\varepsilon_n}Q$ is connected. Then either $Q(I-Q)$ is not injective or $T$ has a non-trivial closed reducing subspace contained in $\Ker K$.
In both cases, $T$ has non-trivial closed invariant subspaces.
\end{cor}

The proof follows from Theorem \ref{theorem2} since we necessarily have $\sigma_e(Q)\subsetneq \sigma(Q)$, so $Q$ has an eigenvalue.

\medskip

Our next result shows that the disconnectedness of the essential spectrum of $T_\varepsilon Q$ can be exploited to isolate its essential spectral components. This will play a crucial role in the proof of the main result of this section.

\begin{lemma}\label{lemmarectangles}
Let $T=H+iK\in\EL(\HH)$, where $H\neq0$, $H$ and $K$ are self-adjoint, and $K$ is compact. Let $Q\in\ST$ be a positive contraction different from $0$ and $I$ with disconnected spectrum. Assume that, for some $\varepsilon>0$, the essential spectrum of $T_\varepsilon Q$ is disconnected. Then there exist two disjoint closed rectangles $R_1$ and $R_2$, symmetric with respect to the real axis, such that
$$
\sigma(T_\varepsilon Q)
=
\bigl(\sigma(T_\varepsilon Q)\cap R_1\bigr)
\cup
\bigl(\sigma(T_\varepsilon Q)\cap R_2\bigr),
$$
with
$$
\sigma(T_\varepsilon Q)\cap R_1\neq\emptyset,
\qquad
\sigma(T_\varepsilon Q)\cap R_2\neq\emptyset,
$$
and
$$
\emptyset\neq
\sigma_e(T_\varepsilon Q)\cap R_1
\subseteq I_1,
\qquad
\emptyset\neq
\sigma_e(T_\varepsilon Q)\cap R_2
\subseteq I_2,
$$
where $I_1$ and $I_2$ are non-empty intervals.
\end{lemma}

\begin{proof}
Since the essential spectrum of $T_\varepsilon Q$ is disconnected, there exist real numbers
$a\leq b<c\leq d$
such that
$$
\sigma_e(T_\varepsilon Q)\subseteq[a,b]\cup[c,d],
$$
with
$$
\sigma_e(T_\varepsilon Q)\cap[a,b]\neq\emptyset,
\qquad
\sigma_e(T_\varepsilon Q)\cap[c,d]\neq\emptyset.
$$

Choose $l\in(b,c)$ and let $
B=[l-\delta,l+\delta]\times\mathbb{R},$
where $\delta>0$ is such that
$$
l-\delta>b
\quad\text{and}\quad
l+\delta<c.
$$
Then
$B\cap\sigma_e(T_\varepsilon Q)=\emptyset.$ Since every point of
$
\partial\sigma(T_\varepsilon Q)\setminus\sigma_e(T_\varepsilon Q)
$
is an isolated spectral point, every point of
$
\sigma(T_\varepsilon Q)\cap B
$
is isolated. As $\sigma(T_\varepsilon Q)\cap B$ is compact, it follows that it is finite.

%Removing small pairwise disjoint neighborhoods of these finitely many points, if necessary, yields two disjoint closed rectangles $R_1$ and $R_2$ satisfying the required properties.
Since the relevant spectral sets are invariant under complex conjugation, the neighborhoods of the finitely many isolated spectral points may be chosen in conjugate pairs. Consequently, the two separating closed rectangles $R_1$ and $R_2$ may be chosen symmetric with respect to the real axis.
\end{proof}

\begin{figure}[H]\label{fig2}
\begin{center}
\begin{tikzpicture}[scale=0.8]

%---------------- Rectángulo R1 ----------------%
\filldraw[fill=gray!10,draw] (-1.2,-2.2) rectangle (1.8,2.2);
\node[black] at (0.3,2.45) {$R_1$};

%---------------- Rectángulo R2 ----------------%
\filldraw[fill=gray!10,draw] (2.35,-2.2) rectangle (5.25,2.2);
\node[black] at (3.8,2.45) {$R_2$};

%---------------- Ejes ----------------%
\draw[black] (-2,0) -- (6,0);
%\draw[blue] (-2,-3.5) -- (-2,3.5);

%---------------- Líneas punteadas ----------------%
\draw[dashed] (1.1,-3.5) -- (1.1,3.5);
\draw[dashed] (3.3,-3.5) -- (3.3,3.5);

%---------------- Intervalos ----------------%
\draw[black,line width=1pt] (-0.9,0) -- (0.5,0);
\node[black,below] at (-0.2,-0.15) {$I_1$};

\draw[black,line width=1pt] (3.9,0) -- (5.0,0);
\node[black,below] at (4.45,-0.15) {$I_2$};

%---------------- Marcas azules ----------------%
\foreach \x/\lab in {
    -0.9/a,
     0.5/b,
     3.9/c,
     5.0/d
}{
    \draw[black] (\x,-0.08) -- (\x,0.08);
    \node[below] at (\x,-0.08) {$\lab$};
}

%---------------- Marcas negras ----------------%
\foreach \x/\lab in {
    %1.1/{\ell-\delta},
    2.2/{l}
    %3.3/{\ell+\delta}
}{
    \draw [black] (\x,-0.08) -- (\x,0.08);
    \node[below] at (\x,-0.08) {$\lab$};
}

%---------------- Puntos ----------------%
\fill (1.55,1.2) circle (1.5pt);
\fill (1.55,-1.8) circle (1.5pt);

\fill (2.45,0) circle (1.5pt);

\fill (2.75,1.6) circle (1.5pt);
\fill (2.55,0.6) circle (1.5pt);
\fill (2.85,-1.8) circle (1.5pt);

\end{tikzpicture}
\caption{Construction of the rectangles $R_1$ and $R_2$}
\end{center}
\end{figure}
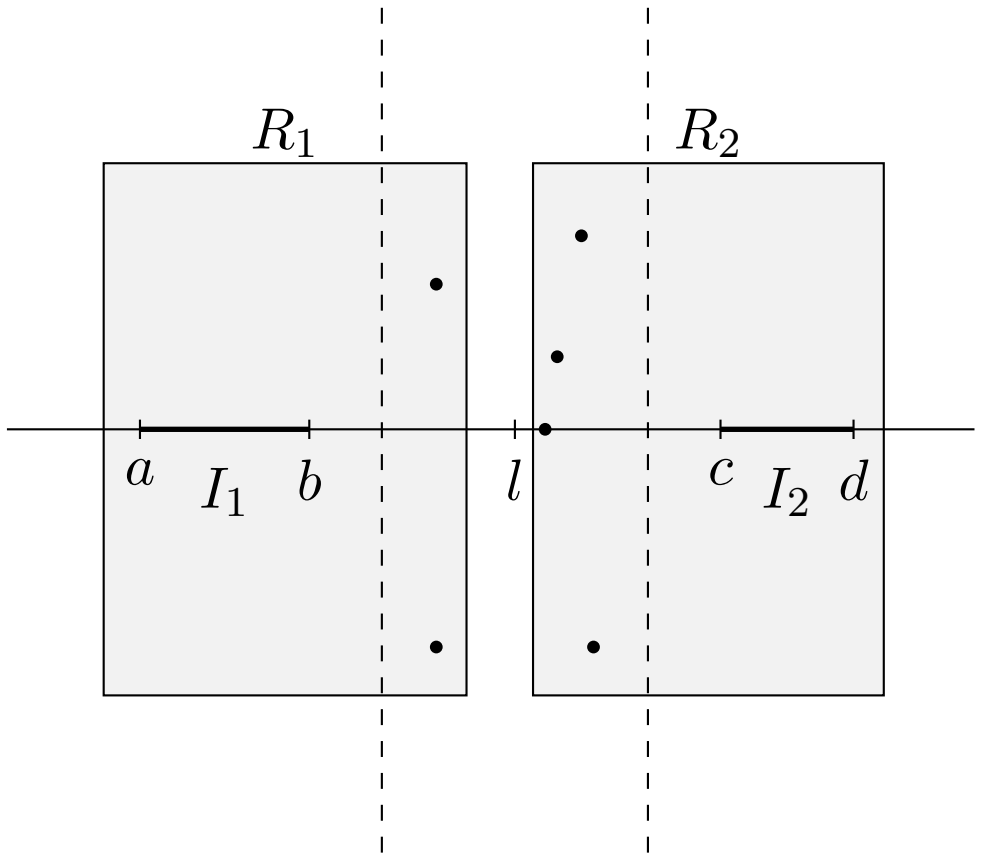

The geometric decomposition of the essential spectrum obtained in the previous lemma leads to the existence of an essentially self-adjoint idempotent with  intertwining properties.

\begin{theorem}\label{idempotentdisconnected}
Let $T=H+iK\in\EL(\HH)$, where $H\neq0$, $H$ and $K$ are self-adjoint, and $K$ is compact. Let $Q\in\ST$ be a positive contraction different from $0$ and $I$. Assume that, for some $\varepsilon>0$, the essential spectrum of $T_\varepsilon Q$ is disconnected. Then there exists an essentially self-adjoint idempotent $V$ such that
$$
T_\varepsilon QV=VT_\varepsilon Q
$$
and
$$
V^*(I-Q)=(I-Q)V.
$$
\end{theorem}

\medskip

\medskip

Before proceeding with the proof, we recall that the \emph{Schwarz conjugate} of a holomorphic function $f$ in a symmetric domain $\Omega$ with respect to the real axis, denoted by $f^\#$, is defined by
$$
f^\#(z)=\overline{f(\overline{z})}, \qquad (z\in \Omega).
$$
Thus, $f=f^\#$ means that
$$f(\overline{z})=\overline{f(z)},
\qquad (z\in \Omega),
$$
or, equivalently, that $f$ is real-valued on the real axis.
In particular, this identity implies that the holomorphic functional calculus, whenever it makes sense,  satisfies
$f(T)^*=f(T^*)$.
%whenever the spectrum of $T$ is a real.

\begin{proof}
By Lemma \ref{lemmarectangles}, there exist two disjoint closed rectangles $R_1$ and $R_2$ symmetric with respect to the real axis such that
$$\sigma(T_\varepsilon Q)
=
(\sigma(T_\varepsilon Q)\cap R_1)
\cup
(\sigma(T_\varepsilon Q)\cap R_2),
$$
$$
\sigma(T_\varepsilon Q)\cap R_1\neq\emptyset,
\qquad
\sigma(T_\varepsilon Q)\cap R_2\neq\emptyset,
$$
and
$$
\emptyset\neq\sigma_e(T_\varepsilon Q)\cap R_1\subseteq I_1,
\qquad
\emptyset\neq\sigma_e(T_\varepsilon Q)\cap R_2\subseteq I_2,
$$
where $I_1$ and $I_2$ are non-empty intervals.

Set
$J_\varepsilon=R_1\cup R_2.$ Since $\mathbb C\setminus J_\varepsilon$ is connected and $R_1$ and $R_2$
are disjoint compact sets, there exists a function $f$, holomorphic on
an open neighborhood of $J_\varepsilon$, such that
$$
f\equiv1\quad\text{on }R_1,
\qquad
f\equiv0\quad\text{on }R_2.
$$
By Runge's theorem, there exists a sequence of polynomials
$\{p_n\}_{n\in\mathbb N}$ converging uniformly to $f$ on an open neighborhood of $J_\varepsilon$.
Consequently, the sequence $\{p_n\}_{n\in\mathbb N}$ converges uniformly on $\sigma_e(T_\varepsilon Q)$ to the characteristic function $\chi_{U_1}$, where
$$
U_1=R_1\cap\sigma_e(T_\varepsilon Q).
$$
Hence,
$$
p_n(T_\varepsilon Q)\longrightarrow V
$$
in norm, and
$$
p_n(T_\varepsilon Q)\longrightarrow\widetilde P
$$
essentially, where $V$ is the Riesz idempotent associated with the decomposition
$$
\sigma(T_\varepsilon Q)
=
(\sigma(T_\varepsilon Q)\cap R_1)
\cup
(\sigma(T_\varepsilon Q)\cap R_2),
$$
and $\widetilde P$ is a non-trivial essential projection.

Since $f=f^\#$, the holomorphic functional calculus yields that
$$
p_n(QT_\varepsilon^*)\longrightarrow V^*.
$$
Write
$
p_n(z)=p_{n,\mathbb R}(z)+iq_{n,\mathbb R}(z),
$
where $p_{n,\mathbb R}$ and $q_{n,\mathbb R}$ have real coefficients. Then
$$
p_n(T_\varepsilon Q)^*
=
p_{n,\mathbb R}(QT_\varepsilon^*)
-
iq_{n,\mathbb R}(QT_\varepsilon^*)
\longrightarrow
V^*,
$$
whereas
$$
p_n(QT_\varepsilon^*)
=
p_{n,\mathbb R}(QT_\varepsilon^*)
+
iq_{n,\mathbb R}(QT_\varepsilon^*)
\longrightarrow
V^*.
$$
Therefore,
$$
q_{n,\mathbb R}(T_\varepsilon Q)\longrightarrow0,
\qquad
p_{n,\mathbb R}(T_\varepsilon Q)\longrightarrow V.
$$

The conclusion now follows from the identity
$$
(I-Q)p_{\mathbb R}(T_\varepsilon Q)
=
p_{\mathbb R}(QT_\varepsilon^*)(I-Q),
$$
which holds for every polynomial $p_{\mathbb R}$ with real coefficients. Finally, $V$ is essentially self-adjoint, since it is the norm limit of essentially self-adjoint operators.
\end{proof}

    % \textcolor{red}{Then $V=P+K_1$ for some compact operator $K$ and some self-adjoint projection $P$ and $[V]_e=[\tilde{P}]_e$.}

     % \textcolor{red}{Let $p_n(z)=q_{n,\R}(z)+i w_{n,\R}(z)$ where $q_{n,\R}(z)$ and $w_{n,\R}(z)$ are polynomials with real coefficients.}

     % \textcolor{red}{Since $TQ$ is essentially self-adjoint it holds $q_{n,\R}(TQ)$ converges essentially to $P$ and $w_{n,\R}(TQ)$ converges essentially to $0$. }

    %  \textcolor{red}{Now, since $R$ is a pure hyponormal operator it holds $Rw_{n,\R}(TQ)=w_{n,\R}(QT^{*})R$ converges to $0$ in norm. }

    %  \textcolor{red}{Then
    % $$RV=\lim_n R_Qp_n(TQ)=\lim_n Rq_{n,\R}(TQ)=\lim_n q_{n,\R}(QT^{*})R,$$
    % and}
    %  \textcolor{red}{$$V^{*}R=\lim_n p_n(TQ)^{*}R=\lim_n (q_{n,\R}(QT^{*})-iw_{n,\R}(QT^{*}))R=\lim_n q_{n,\R}(QT^{*})R=RV.$$}

    %  \textcolor{red}{Then, $V^{*}R=RV$ and taking adjoints we get $V^{*}R^{*}=R^{*}V$, so it holds $(I-Q)V=V^{*}(I-Q)$. Finally, $V\in \{TQ\}'$ since $V$ is a norm-limit of polynomials in $TQ$.}

\begin{cor}\label{coridempotentes}
Let $T=H+iK\in\EL(\HH)$, where $H\neq0$, $H$ and $K$ are self-adjoint, and $K$ is compact. Let $Q\in\ST$ be a positive contraction different from $0$ and $I$ with disconnected spectrum. Assume that, for some $\varepsilon>0$, both
$$
\sigma_e(T_\varepsilon Q)
\quad\text{and}\quad
\sigma_e(T_\varepsilon^{*}(I-Q))
$$
are disconnected. Then there exist non-trivial essentially self-adjoint idempotents $V$ and $L$ such that
$$
\sigma(V)=\sigma_e(V)=\sigma(L)=\sigma_e(L)=\{0,1\},
$$
$$
T_\varepsilon QV=VT_\varepsilon Q,
\qquad
V^{*}(I-Q)=(I-Q)V,
$$
and
$$
T_\varepsilon^{*}(I-Q)L
=
LT_\varepsilon^{*}(I-Q),
\qquad
L^{*}Q
=
QL.
$$
\end{cor}

\medskip

\medskip

The proof follows upon applying Theorem \ref{theorem2} and Theorem \ref{idempotentdisconnected} to both $T$ and $T^{*}$ just noticing $Q\in\ST$ if and only if $(I-Q)\in\mathcal{S}_{T^{*}}$. Recall that neither $V$ nor $L$ are trivial since $\sigma_e(V)=\sigma_e(L)=\{0,1\}$.

\medskip

\begin{cor}
Let $T=H+iK\in\EL(\HH)$, where $H\neq0$, $H$ and $K$ are self-adjoint, $K\geq0$, and $K$ is compact and injective. Let $Q\in\ST$ be a positive contraction different from $0$ and $I$ with disconnected spectrum, and let $V$ and $L$ be the essentially self-adjoint idempotents given by Corollary \ref{coridempotentes}. If either
$$
m_1\bigl(\sigma((I-Q)V)\bigr)=0
$$
or
$$
m_1\bigl(\sigma(QL)\bigr)=0,
$$
then $T$ has a non-trivial closed invariant subspace.
\end{cor}

\begin{proof}
Since
$$
R_{Q,\varepsilon}V
=
\lim_{n\to\infty}
R_{Q,\varepsilon}p_{n,\mathbb R}(T_\varepsilon Q)
$$
in norm, and each operator
$
R_{Q,\varepsilon}p_{n,\mathbb R}(T_\varepsilon Q)
$
is hyponormal, it follows that $R_{Q,\varepsilon}V$ is also hyponormal. Moreover, its imaginary part is
$$
-(I-Q)V.
$$
Therefore, if
$
m_1\bigl(\sigma((I-Q)V)\bigr)=0,
$
then $R_{Q,\varepsilon}V$ is normal. Consequently,
$$
\sqrt{\frac{\varepsilon}{2\|H\|}}\,K^{1/2}Q(I-Q)V=0.
$$
The conclusion now follows since the injectivity of $K$ implies $Q(I-Q)V=0$ and, since $V\neq 0$, it holds $Q(I-Q)$ is not injective.  The proof in the case
$
m_1\bigl(\sigma(QL)\bigr)=0
$
is entirely analogous.
\end{proof}

\begin{cor}\label{corVorLisaprojection}
Let $T=H+iK\in\EL(\HH)$, where $H\neq0$, $H$ and $K$ are self-adjoint, $K\geq0$, and $K$ is compact. Let $Q\in\ST$ be a positive contraction different from $0$ and $I$ with disconnected spectrum, and let $V$ and $L$ be the non-trivial essentially self-adjoint idempotents given by Corollary \ref{coridempotentes}. If either $V$ or $L$ is an orthogonal projection, then either $Q(I-Q)$ is not injective or $T$ has a non-trivial closed reducing subspace. In both cases, $T$ has non-trivial closed invariant subspaces.
\end{cor}
\begin{proof}
Assume that $V=V^*=P$ is an orthogonal projection. Since
$
P(I-Q)=(I-Q)P
$
and
$
T_\varepsilon QP=PT_\varepsilon Q,
$
it follows that
% $
% PQ=QP.
% $
% Hence,
\begin{align*}
P(I-Q)T_\varepsilon Q
&=(I-Q)PT_\varepsilon Q\\
&=(I-Q)T_\varepsilon QP\\
&=(I-Q)T_\varepsilon PQ,
\end{align*}
and therefore
$$
(I-Q)[T_\varepsilon,P]Q=0.
$$
Consequently, either $Q(I-Q)$ is not injective or
$
T_\varepsilon P=PT_\varepsilon.
$
In either case, $T$ has a non-trivial closed invariant subspace. The proof in the case where $L$ is an orthogonal projection is analogous.
\end{proof}

\smallskip

The preceding results reduce the problem to understanding the idempotent $V$. A fundamental question is whether $V$ is an orthogonal projection, or equivalently, whether
$\|V\|=1.$ 

\smallskip

A sufficient condition is that every polynomial in $T_\varepsilon Q$ be normaloid, that is,
$$
r(p(T_\varepsilon Q))=\|p(T_\varepsilon Q)\|
$$
for every polynomial $p$. Indeed, assuming that
$Q(I-Q)$ is injective
and that $T$ admits no non--trivial closed reducing subspace contained in $\Ker K$,
Lemma \ref{lemma1} yields
$$
\sigma(p(T_\varepsilon Q))
=
\sigma_e(p(T_\varepsilon Q))
$$
for every polynomial $p$. Hence, if $K\geq0$ is compact,
$$
\|V\|
=
\lim_{n\to\infty}\|p_n(T_\varepsilon Q)\|
=
\lim_{n\to\infty}r(p_n(T_\varepsilon Q))
=
\lim_{n\to\infty}r_e(p_n(T_\varepsilon Q))
=
\lim_{n\to\infty}\|p_n(T_\varepsilon Q)\|_e
=
\|V\|_e
=
1.
$$
Therefore, $V$ would be an orthogonal projection.

\medskip

The next theorem shows, however, that this hypothesis is far from automatic. In fact, requiring every polynomial in $T_\varepsilon Q$ to be normaloid forces a strong structural conclusion: either $Q(I-Q)$ is not injective or $T$ is self-adjoint.

\smallskip

\begin{theorem}\label{theoremnormaloid}
Let $T=H+iK\in\EL(\HH)$, where $H\neq0$, $H$ and $K$ are self-adjoint, $K\geq0$, and $K$ is compact. Let $Q\in\ST$ be a positive contraction different from $0$ and $I$ such that $Q(I-Q)$ is injective. Assume  that $T$ admits no non-trivial closed reducing subspace contained in $\Ker K$. Suppose that, for some $\varepsilon>0$,
$$
\|p(T_\varepsilon Q)\|
=
r\bigl(p(T_\varepsilon Q)\bigr)
$$
for every polynomial $p$. Then $T_\varepsilon Q$ is self-adjoint.
\end{theorem}

\begin{proof}
% Since $T$ has no eigenvalues,
By the assumptions on $T$ and $Q$,  Lemma \ref{lemma1} implies that
$$
\sigma(T_\varepsilon Q)=\sigma_e(T_\varepsilon Q)\subseteq\mathbb R.
$$
Hence, for every polynomial $p$,
$$
\sigma(p(T_\varepsilon Q))
=
\sigma_e(p(T_\varepsilon Q)),
$$
and therefore
$$
r(p(T_\varepsilon Q))
=
r_e(p(T_\varepsilon Q))
=
\|p(T_\varepsilon Q)\|_e,
$$
where the last equality follows from the fact that $p(T_\varepsilon Q)$ is essentially normal.

We next show that $\sigma(T_\varepsilon Q)$ is a spectral set for $T_\varepsilon Q$. Let $f$ be a rational function with poles off $\sigma(T_\varepsilon Q)$. By Runge's theorem, there exists a sequence of polynomials $\{p_n\}_{n\in\mathbb N}$ converging uniformly to $f$ on a neighborhood of $\sigma(T_\varepsilon Q)$. Consequently,
$$
p_n(T_\varepsilon Q)\longrightarrow f(T_\varepsilon Q)
$$
in norm. Using the hypothesis that every polynomial in $T_\varepsilon Q$ is normaloid, we obtain
\begin{align*}
\|f(T_\varepsilon Q)\|
&=\lim_{n\to\infty}\|p_n(T_\varepsilon Q)\|\\
&=\lim_{n\to\infty}r(p_n(T_\varepsilon Q))\\
&=\lim_{n\to\infty}r_e(p_n(T_\varepsilon Q))\\
&=\lim_{n\to\infty}\|p_n(T_\varepsilon Q)\|_e\\
&=\|f(T_\varepsilon Q)\|_e.
\end{align*}

Since $f(T_\varepsilon Q)$ is the norm limit of essentially normal operators, it is itself essentially normal. Thus,
$$
\|f(T_\varepsilon Q)\|
=
\|f(T_\varepsilon Q)\|_e
=
r_e(f(T_\varepsilon Q))
\leq
r(f(T_\varepsilon Q))
\leq
\|f(T_\varepsilon Q)\|,
$$
and hence
$$
\|f(T_\varepsilon Q)\|
=
r(f(T_\varepsilon Q)).
$$

Finally, since $\sigma(T_\varepsilon Q)\subseteq\mathbb R$, it has empty interior and connected complement. Therefore,
$$
R(\sigma(T_\varepsilon Q))
=
C(\sigma(T_\varepsilon Q)).
$$
It follows that $\sigma(T_\varepsilon Q)$ is a spectral set for $T_\varepsilon Q$, and von Neumann's theorem (see \cite[Theorems B, L and vN]{clancey}) implies that $T_\varepsilon Q$ is normal. Since its spectrum is contained in $\mathbb R$, the operator $T_\varepsilon Q$ is self-adjoint.
\end{proof}

\begin{cor}
Let $T=H+iK\in\EL(\HH)$, where $H\neq0$, $H$ and $K$ are self-adjoint, $K\geq0$  is compact. Assume that
$
\sigma_p(T)=\emptyset.
$
Let $Q\in\ST$ be a positive contraction different from $0$ and $I$. Suppose that, for some $\varepsilon>0$,
$$
\|p(T_\varepsilon Q)\|
=
r\bigl(p(T_\varepsilon Q)\bigr)
$$
for every polynomial $p$. Then one of the following holds:
\begin{enumerate}
    \item $Q(I-Q)$ is not injective;
    \item $T$ has a non-trivial closed reducing subspace contained in $\Ker K$;
    \item $K=0$, that is, $T$ is self-adjoint.
\end{enumerate}
In particular, $T$ has non-trivial closed invariant subspaces.
\end{cor}

\begin{proof}
By Theorem \ref{theoremnormaloid}, it is enough to observe that the imaginary part of $T_\varepsilon Q$ is given by
$$
\frac{T_\varepsilon Q-QT_\varepsilon^*}{2i}
=
\frac{\varepsilon}{2\|H\|}QKQ.
$$
Hence, if $T_\varepsilon Q$ is self-adjoint, then
$
QKQ=0.
$
Since $K\geq0$, this implies
$
KQ=0,
$
and therefore
$
K=0,
$
because $Q$ is injective.
\end{proof}

\smallskip

The following observation illustrates how the construction of Theorem \ref{idempotentdisconnected} behaves when a non-trivial invariant subspace is already available.

\smallskip

\begin{rem}
Suppose that $T\in\EL(\HH)$ admits a non-trivial closed invariant subspace. Then there exists a non-trivial orthogonal projection $P\in\EL(\HH)$ such that
$
(I-P)TP=0.
$
If $T_\varepsilon$ is one of the transformations introduced in Lemma \ref{lemma10barra}, then
$$
\sigma\!\left(\left.T_\varepsilon\right|_{P(\HH)}\right)\subseteq[1,1+\varepsilon].
$$
Consequently,
$$
\sigma(T_\varepsilon P)\subseteq\{0\}\cup[1,1+\varepsilon],
$$
with
$$
\sigma(T_\varepsilon P)\cap[1,1+\varepsilon]\neq\emptyset,
\qquad
0\in\sigma(T_\varepsilon P).
$$
Thus, applying the construction of Theorem \ref{idempotentdisconnected} to $T_\varepsilon P$ recovers the projection $P$.

Likewise, $I-P$ is a non-trivial orthogonal projection associated with a non-trivial closed invariant subspace of $T_\varepsilon^*$. Motivated by this model case, we shall henceforth assume that the non-trivial essentially self-adjoint idempotents $V$ and $L$ obtained from Theorem \ref{idempotentdisconnected} for $T_\varepsilon Q$ and $T_\varepsilon^*(I-Q)$, respectively, satisfy
$L=I-V$.
\end{rem}

\begin{theorem}\label{propdunfordTsquare}
Let $T=H+iK\in\EL(\HH)$ where $H\neq0$ and $K\geq0$ is compact. Let $Q\in\ST$ be a positive contraction different from $0$ and $I$ with disconnected spectrum. Assume that, for some $\varepsilon>0$, both
$$
\sigma_e(T_\varepsilon Q)
\quad\text{and}\quad
\sigma_e(T_\varepsilon^{*}(I-Q))
$$
are disconnected. Let $V$ and $L$ be the non--trivial essentially self--adjoint idempotents given by Corollary \ref{coridempotentes}. If
$
L=I-V,$
then $T$ has a non--trivial closed invariant subspace.
\end{theorem}
\begin{proof}
  Since $L^{*}Q=QL$ we have $(I-V^{*})Q=Q(I-V)$, so $V^{*}Q=QV$.
   
   Moreover, $(I-Q)V=V^{*}(I-Q)$, so
   $$V-V^{*}=QV-V^{*}Q=0.$$
   
    Therefore, $V$ is an orthogonal projection and the result follows from Corollary \ref{corVorLisaprojection}.
\end{proof}

Note that  we have
$
Q\in\mathcal{S}_{T^n}
$
for every $n\in\mathbb N$ (see \cite{clemgallard}). Moreover, under the assumptions that $K$ is compact and $\sigma(Q)=\sigma_e(Q)$, arguing as in the proof of Theorem \ref{theorem2}, for each $n\in\mathbb N$ there exists $\varepsilon_n>0$ such that
$
\sigma_e(T_\varepsilon^nQ)
$
is disconnected whenever $0<\varepsilon<\varepsilon_n$. Therefore, for every $n\in\mathbb N$, Theorem \ref{idempotentdisconnected} yields a non--trivial essentially self--adjoint idempotent $V_n$ satisfying the identities of Corollary \ref{coridempotentes}.

In particular, given $n\in\mathbb N$, we may choose a fixed
$$
0<\varepsilon\leq\min\{\varepsilon_j:1\leq j\leq n\},
$$
and obtain non--trivial essentially self--adjoint idempotents
$$
V_1,\ldots,V_n,
$$
where, for each $1\leq j\leq n$, the idempotent $V_j$ satisfies the conclusions of Corollary \ref{coridempotentes} with $T_\varepsilon$ replaced by $T_\varepsilon^j$.

%Notice that under the assumptions $K$ compact and $\sigma(Q)=\sigma_e(Q)$, given $n\in\N$ we have  $Q\in\mathcal{S}_{T^n}$ and there exists some $\varepsilon_n>0$ such that $\sigma_e(T_\varepsilon^n Q)$ is disconnected for every $0<\varepsilon<\varepsilon_n$ with a procedure similar to Theorem \ref{theorem2}. Then, for every $n\in\N$ we can apply the procedure of Theorem \ref{idempotentdisconnected} to obtain an idempotent $V_n$ verifying the identities from Corollary \ref{coridempotentes}. In particular, given $n\in\N$ we can find non--trivial essentially self--adjoint idempotents $V_1\dots V_n$ verifying the conditions of Corollary \ref{coridempotentes} for  $T_\varepsilon^j$ for $1\leq j\leq n$ and $0<\varepsilon\leq\min\{\varepsilon_j:1\leq j\leq n\}$ fixed.

\begin{theorem}
Let $T\in\EL(\HH)$ where $H\neq0$ and $K$ is compact. Let $Q\in\ST$ be a positive contraction different from $0$ and $I$ with disconnected spectrum. Assume that, for some fixed $\varepsilon>0$, and for every $n\in\mathbb N$, there exists a non--trivial essentially self--adjoint idempotent $V_n$ satisfying the conclusions of Corollary \ref{coridempotentes} with $T_\varepsilon$ replaced by $T_\varepsilon^n$. If
$$
V_n=V_m
$$
for some distinct $n,m\in\mathbb N$, then $T$ has a non--trivial closed invariant subspace.
\end{theorem}

\begin{proof}
Without loss of generality, assume that $n>m$. Since $V_n=V_m$, we have
$$
V_nT_\varepsilon^nQ
=
T_\varepsilon^nQV_n
=
T_\varepsilon^{\,n-m}V_mT_\varepsilon^mQ
=
T_\varepsilon^{\,n-m}V_nT_\varepsilon^mQ.
$$
As we can assume both $T_\varepsilon$ and $Q$ have dense range, it follows that
$$
T_\varepsilon^{\,n-m}V_n
=
V_nT_\varepsilon^{\,n-m}.
$$

This implies $\Ran V_n$ is a non--trivial closed invariant subspace for $T_\varepsilon^{n-m}$. We show that this implies the existence of a non--trivial closed invariant subspace for $T_\varepsilon$. Since we can assume $T_\varepsilon$ has no eigenvalues we have
$$
\sigma(T_\varepsilon)=\sigma_e(T_\varepsilon)\subseteq[1,1+\varepsilon],
$$
we have
$
0\notin\sigma(T_\varepsilon).
$
Let
$
f(z)=z^{\frac{1}{n-m}},
$
defined on the simply connected open set
$
\Omega=\mathbb C\setminus\Gamma,
$
where $\Gamma$ is any $\mathcal{C}^1$-curve joining $0$ to $\infty$ and satisfying $\Gamma\cap\mathbb R=\{0\}$. By Runge's theorem, there exists a sequence of polynomials $\{p_k\}_{k\in\mathbb N}$ converging uniformly on compact subsets of $\Omega$ to $f$.
Since
$$
\sigma(T_\varepsilon^{n-m})\subseteq\Omega,
$$
the Riesz functional calculus implies that
$$
p_k(T_\varepsilon^{n-m})\longrightarrow T_\varepsilon
$$
in operator norm.

Now let $x$ be a cyclic vector for $T_\varepsilon$. Then, for every $j\geq0$,
$$
\lim_{k\to\infty}p_k(T_\varepsilon^{n-m})^jx
=
T_\varepsilon^jx.
$$
Hence, every vector of the form $T_\varepsilon^jx$ belongs to the closed linear span of
$$
\{T_\varepsilon^{{(n-m)}k}x:k\geq0\}.
$$
Since $x$ is cyclic for $T_\varepsilon$, it follows that it is also cyclic for $T_\varepsilon^{n-m}$. Therefore, if $T_\varepsilon^{n-m}$ has a non--trivial closed invariant subspace, then so does $T_\varepsilon$, completing the proof.
\end{proof}

% Applying the Dunford functional calculus exactly as in the proof of Theorem \ref{propdunfordTsquare}, we conclude that $T_\varepsilon$ admits a non--trivial closed invariant subspace. Here we use the fact that
% $$
% \sigma(T_\varepsilon^{\,n-m})
% \subseteq
% [1,(1+\varepsilon)^{\,n-m}],
% $$
% so that the same argument applies.

\section{A final remark on operators with diagonalizable real part}

Foia\c{s}, Hamid, Onica and Pearcy raised in \cite{hamidonica} the question of what can be proved, within the framework of the Aronszajn--Smith procedure for operators with compact imaginary part, under the additional assumption that the real part of $T$ is diagonalizable.

\smallskip

A first answer to this question was obtained in \cite{clemgallard}. There it was shown that, if $H$ is diagonalizable and $K$ is a positive trace-class operator, then every positive contraction $Q\in\ST$ satisfies
$$
KQ(I-Q)=0.
$$
Equivalently, the operator $R_Q$ introduced in Section~3 is normal.

\smallskip

We will show that, when the real part of $T$ is diagonalizable and the imaginary part is positive, the existence of a non-trivial closed invariant subspace is completely characterized by the existence of a positive contraction satisfying a simple operator inequality.

\begin{theorem}\label{thmHdiagonal}
Let $T=D+iK\in\EL(\HH)$, where $D$ is a self-adjoint diagonal operator and $K\geq0$. Then $T$ has a non-trivial closed invariant subspace if and only if there exists a non-trivial positive contraction $Q\in\ST$ such that
$$
QKQ\leq Q^2KQ^2.
$$
\end{theorem}

\begin{proof}
First assume that
$$
QKQ\leq Q^2KQ^2.
$$
Then
$$
2Q^2KQ^2-Q^2KQ-QKQ^2\geq\Delta_K\geq0.
$$

If $Q(I-Q)$ is not injective, then $T$ has a non-trivial closed invariant subspace. Hence we may assume that $Q(I-Q)$ is injective. It follows that
$$
2QKQ-QK-KQ\geq0,
$$
or equivalently,
$$
\frac{1}{i}(QD-DQ)=KQ+QK-2QKQ\leq0.
$$
Since $\langle(QD-DQ)e,e\rangle=0$ for every eigenvector $e$ of $D$, we conclude that
$$
KQ+QK-2QKQ=0.
$$
Consequently, $\Delta_K=0$, that is, $KQ(I-Q)=0$.  Therefore $K=0$ and $T$ is self-adjoint.

\smallskip

For the converse, let $M\subset\HH$ be a non-trivial closed $T$-invariant subspace, and let $Q=P_M$ be the orthogonal projection onto $M$. Since $M$ is $T$-invariant,
$$
(I-Q)TQ=0.
$$
Hence $(I-Q)TQ$ is self-adjoint, so $Q\in\mathcal{S}_T$. Moreover, as $Q$ is a projection, we have $Q^2=Q$, and therefore
$$
Q^2KQ^2=QKQ.
$$
In particular,
$$
Q^2KQ^2\geq QKQ.
$$
This shows that every non-trivial closed $T$-invariant subspace gives rise to a projection $Q\in\mathcal{S}_T$ satisfying the required inequality, completing the proof.
\end{proof}

\begin{remark}
The operator inequality in Theorem \ref{thmHdiagonal}
$$
QKQ\leq Q^2KQ^2
$$
can be reformulated as a factorization relation by means of the Douglas factorization theorem \cite[Theorem~1]{Douglas1966}.
Recall that if $A,B\in\EL(\HH)$ then the following are equivalent:
\begin{enumerate}
    \item $\operatorname{Ran}(A)\subseteq \operatorname{Ran}(B)$;
    \item there exists $\lambda\geq 0$ such that
    \[
    AA^*\leq \lambda^2BB^*;
    \]
    \item there exists an operator $C\in\mathcal{L}(\mathcal{H})$ such that
    $A=BC$.
\end{enumerate}
Moreover, there is a unique operator $C$ satisfying
\[
A=BC,\qquad
\operatorname{Ran}(C)\subseteq\overline{\operatorname{Ran}(B^*)},
\]
and this operator satisfies
\[
\|C\|^2=\inf\{\mu\geq0:AA^*\leq\mu BB^*\}.
\]
In particular, if $AA^*\leq BB^*$, then $C$ may be chosen to be a contraction.

\smallskip

To apply Douglas theorem, let
$$
A=QK^{1/2},
\qquad
B=Q^2K^{1/2}.
$$
Then
$$
AA^*
=(QK^{1/2})(QK^{1/2})^*
=QKQ,
$$
and
$$
BB^*
=(Q^2K^{1/2})(Q^2K^{1/2})^*
=Q^2KQ^2.
$$
Therefore, $QKQ\leq Q^2KQ^2$ is equivalent to the existence of a contraction
$C\in\mathcal{L}(\mathcal{H})$ such that
\begin{equation}\label{factor Q}
QK^{1/2}=Q^2K^{1/2}C,
\end{equation}
or equivalently, taking adjoints,
$$
K^{1/2}Q=C^*K^{1/2}Q^2.
$$
Broadly speaking, \eqref{factor Q} says that $QK^{1/2}$ factors through $Q^2K^{1/2}$. In particular, when $Q$ is an injective operator, the intertwining relation holds
$$K^{1/2}=QK^{1/2}C.$$
\end{remark}

We restate Theorem \ref{thmHdiagonal} for the sake of completeness: 

\begin{cor}
Let $T=D+iK\in\EL(\HH)$, where $D$ is a self-adjoint diagonal operator and $K\geq0$. Then $T$ has a non-trivial closed invariant subspace if and only if there exists a non-trivial positive contraction $Q\in\ST$ and a contraction $C$ such that $QK^{1/2}=Q^2K^{1/2}C$.
\end{cor}

As an immediate consequence of Theorem \ref{thmHdiagonal}, we also obtain the following corollary.

\begin{cor}
Let $T=D+iK\in \EL(\HH)$, where $D$ is self-adjoint diagonal and $K\geq 0$ is nonzero. Then every self-adjoint operator $Q\in\mathcal{S}_T$ satisfying
$$
Q^2KQ^2\geq QKQ
$$
has $0$ or $1$ as an eigenvalue.
\end{cor}

Theorem \ref{thmHdiagonal} also yields the following criterion for the existence of a reducing subspace contained in the kernel of $K$, in the spirit of  
\cite{hamidonica}.

\begin{cor}
Let $T=H+iK\in \EL(\HH)$, where $K\geq0$ is nonzero, and suppose that $H$ has an eigenvalue $\lambda$. If there exists $Q\in\mathcal{S}_T$ self--adjoint such that 
$$
Q^2KQ^2\geq QKQ,
$$
then, either $Q(I-Q)$ is not injective or $T$ has a non-trivial closed reducing subspace $M\subseteq\Ker K$. Therefore, if $T$ is not a multiple of the identity and $Q(I-Q)$ is injective, then $T$ has non-trivial closed hyperinvariant subspaces.
\end{cor}

\begin{proof}
Assuming $Q(I-Q)$ is injective, in the proof of the previous theorem we showed
$$QHe-HQe=i(KQe+QKe-2QKQe)=0,$$
for every $e\in\HH$ satisfying $He=\lambda e$, so
$$
HQe=\lambda Qe
$$
and the eigenspace $\Ker(H-\lambda I)$ is invariant under $Q$.

Now, let $e\in\Ker(H-\lambda I)$. Since we have 
$$0\leq \Delta_K\leq -Q(KQ+QK-2QKQ)Q,$$
it holds $\Delta_Ke=0$ and
$$
KQe+QKe=2QKQe.
$$
Applying $Q$ and using that $Qe\in\Ker(H-\lambda I)$, we obtain
$$
QKQ^2e+Q^2KQe=2Q^2KQ^2e.
$$
On the other hand, $\Delta_Ke=0$ implies
$$
KQ(I-Q)e=0,
$$
or equivalently, $KQe=KQ^2e$. Hence
$$
Q^2KQ^2e=Q^2KQe,$$
so 
$$QKQ^2e=Q^2KQ^2e.$$

And using $KQe=KQ^2e$ we have 
$$
QKQe=Q^2KQe.
$$
Since $Q(I-Q)$ is injective, it follows that
$$
KQe=KQ^2e=0.
$$

Finally, $Q$ is injective on $\Ker(H-\lambda I)$ and $\Ker(H-\lambda I)$ is $Q$-invariant. Therefore $Ke=0$ for every $e\in\Ker(H-\lambda I)$, that is,
$$
\Ker(H-\lambda I)\subseteq\Ker K.
$$
Hence $\Ker(H-\lambda I)$ is a non-trivial reducing subspace for $T$, the conclusion follows.
\end{proof}

\section*{Acknowledgements}

This work is part of the first author's doctoral thesis that is being pursued under the supervision of the second author.

\section*{Declaration of AI Assistance}

The authors did not use any AI tool for neither the inspiration nor the proofs of the results included in this manuscript.

\end{document}